\documentclass[11pt]{amsart}
\usepackage{amsmath,amssymb,latexsym,soul,cite,mathrsfs}
\usepackage{color,enumitem,graphicx}
\usepackage[colorlinks=true,urlcolor=blue,
citecolor=red,linkcolor=blue,linktocpage,pdfpagelabels,
bookmarksnumbered,bookmarksopen]{hyperref}
\usepackage[english]{babel}
\usepackage[left=2.8cm,right=2.8cm,top=2.8cm,bottom=2.8cm]{geometry}
\usepackage[hyperpageref]{backref}
\usepackage{lipsum}
\numberwithin{equation}{section}
\usepackage{mathtools, nccmath}
\usepackage{bbm}
\usepackage{tcolorbox}
\usepackage{tikz}
\usetikzlibrary{arrows.meta}
\newtheorem{thm}{Theorem}[section]
\newtheorem{lem}[thm]{Lemma}
\newtheorem{cor}[thm]{Corollary}
\newtheorem{prp}[thm]{Proposition}
\theoremstyle{definition}
\newtheorem{dfn}[thm]{Definition}
\theoremstyle{remark}
\newtheorem{rem}[thm]{Remark}
\newcommand{\R}{\mathbb{R}}
\newcommand{\N}{\mathbb{N}}
\title[Stability of heat flow for small initial data sets]{
Stability of heat flow for small initial data sets}
\author[J. Tenan]{Jacopo Tenan}
\address[Jacopo Tenan]{Universit\`a degli Studi di Roma "Tor Vergata", Dipartimento di Matematica, Via della Ricerca Scientifica, 00133, Roma, Italy}
\email{tenan@mat.uniroma2.it}
\date{\today}
\begin{document}
\begin{abstract}
In this short note, we consider a heat-type flow for suitably small, in a precise sense, asymptotically Euclidean initial data sets. After reviewing long time convergence to Euclidean space in this case, we remark that the linear momentum is constant along the flow and study the stability of the negative part of the density of the system in $L^1$ norm. As a corollary, we deduce a lower bound on the energy of the system, depending on the smallness of the initial data, provided the dominant energy condition is satisfied. 
\end{abstract}
\maketitle
\section{Introduction}\label{sect1}
Asymptotically Euclidean manifolds model isolated gravitational systems when the observer is far away from the source of gravitational energy. Mathematically, those arise as Riemannian manifolds $(M,g)$ diffeomorphic, outside a compact set $B\subset M$, to $\R^3\setminus \overline{\mathbb B}_1(\vec 0)$, which metric satisfies, for some constant $C>0$,
\begin{equation}\label{decayg-geuclC}
\left|\partial^k\left(g-g_{\textup{Eucl}}\right)\right|\leq Cr^{-\frac{n-2}{2}-|k|-\delta},
\end{equation}
where $k$ is a multi-index, $\left(g_\textup{Eucl}\right)_{ij}=\delta_{ij}$ is the Euclidean metric, $r$ is the distance from the Euclidean origin, and $\delta\in (0,\frac{n-2}2]$. Note that the asymptotics remain true for any smaller $\delta>0$. In the following, we will always assume $\delta<\frac{n-2}2$. 
\\
\indent We will be particularly interested in \textit{initial data sets}. We consider \textit{asymptotically Euclidean} initial data sets of order $\delta\in\left(0,\frac{n-2}2\right)$, i.e. triples $(M,g,K)$ where $(M,g)$ is an asymptotically Euclidean manifold of order $\delta$, and $K$ is such that 
\begin{equation}\label{decayKC}
\left|\partial^h K\right|\leq Cr^{-\frac{n}2-|h|-\delta},
\end{equation}
for every multi-index $h$. To be relevant from a General Relativity point of view, we will always ask the triple $(M,g,K)$ to satisfy the system 
\begin{equation}\label{defmuJ05}
\begin{cases}
\mu=\frac12\left(\textup{Scal}_g-|K|^2+\left(\textup{tr}_g K\right)^2\right)\\
J=\nabla\cdot\left(K-\left(\textup{tr}_gK\right)g\right),
\end{cases}
\end{equation}
where $\mu\in C^\infty(M)$ and $J\in \Omega^{\infty}(M)$ are such that $|\mu|,|J|\in L^1(M)$.\\
\indent In this note, we study a geometric flow arising from a specific class of asymptotically Euclidean initial data sets. In particular, in the following we deal with, for $\varepsilon>0$ suitably small and $k_0,h_0\in\N\cup\{0\}$, an initial data set $(M^n,g_0,K_0)$ of dimension $n\geq 3$, such that $M^n$ is diffeomorphic to $\R^n$ and $g_0$ and $K_0$ satisfy
\begin{equation}\label{smallfirstdfn}
\left|\partial^k\left(g_0-g_{\textup{Eucl}}\right)\right|\leq \varepsilon r^{-\frac{n-2}{2}-|k|-\delta},\qquad \left|\partial^h K_0\right|\leq \varepsilon r^{-\frac{n}2-|h|-\delta},
\end{equation}
for every $k,h$ multi-index with $0\leq |k|\leq k_0$  and $0\leq |h|\leq h_0$ integer, and \eqref{decayg-geuclC} and \eqref{decayKC} for every multi-index $k,h$. Note that \eqref{smallfirstdfn} is a particular case of \eqref{decayg-geuclC} and \eqref{decayKC} where the constant $C$ is replaced by a small parameter $\varepsilon$. We consider these triples as initial data for the geometric flow 
\begin{equation}\label{heateq14}
\frac{\partial g_t}{\partial t}=-2\textup{Ric}_{g_t}, \qquad \frac{\partial K_t}{\partial t}=\Delta_{\mathcal L} K_t,
\end{equation}
where $\Delta_{\mathcal L}$ is the Hodge-DeRham-Lichnerowicz Laplacian at time $t$. We interpret this system of equations as a kind of heat equation for the initial data set $(M^n,g_0,K_0)$. In fact, this is the combination of the Ricci flow for the metric, which has the well-known interpretation of a heat-like equation for the metric, and the natural extension of the standard heat equation to bilinear forms. Note that this system of equations is not completely coupled, but a solution to the second equation needs a solution to the Ricci flow $g_t$ to exist. Such an evolution for initial data sets has been recently considered by Carfora-Marzuoli in \cite{carforamarzuoli}, in the case of compact initial data set. We highlight that our point of view is quite different from that in \cite{carforamarzuoli}. In fact, Carfora-Marzuoli couple \eqref{heateq14} with an evolution equation (again of heat-type) for the densities $\mu$ and $J$ of the initial data set \eqref{defmuJ05}, while we are interested in studying these quantities along the flow \eqref{heateq14}, as we better explain below.
\\
\indent Interpreting the flow \eqref{heateq14} as a dynamical system, the flat initial data set $(M^n,g_\textup{Eucl},0)$ is an \textit{equilibrium point}. Thus, initial data sets satisfying \eqref{smallfirstdfn} are small smooth perturbations of this equilibrium point. We state the first result of this note. For sake of brevity, with an abuse of notation we allow the value $h_0=-1$ to indicate that $K_0$ satisfies merely \eqref{decayKC} for every $h\geq 0$ and not the small parameter version contained in \eqref{smallfirstdfn}.
\begin{thm}[Asymptotic stability]\label{mainthm15}
Fix $n\geq 3$ and $\delta\in \left(0,\frac{n-2}2\right)$. There exists a $\varepsilon_0(n,\delta)>0$ such that the following holds. If $(M^n,g_0,K_0)$ satisfies \eqref{smallfirstdfn} with $\varepsilon<\varepsilon_0$, $k_0\geq 2$, $h_0\geq -1$, then the solution $(M^n,g_t,K_t)$ to the system \eqref{heateq14}, with initial datum $(M^n,g_0,K_0)$, is defined for every $t\in [0,\infty)$ and converges to $(\R^n,g_\textup{Eucl},0)$ as $t\to\infty$, in the sense that 
\begin{equation}\label{eq17}
\left\|g_t-g_\textup{Eucl}\right\|_{W^{k,\infty}_{-\frac{n-2}2-\delta'}}+ \left\|K_t\right\|_{W^{h,\infty}_{-\frac{n}2-\delta'}}\stackrel{t\to\infty}{\longrightarrow 0},
\end{equation}
for some $\delta'>0$ strictly smaller than the $\delta$ in \eqref{smallfirstdfn} and for every $k,h\in\N\cup\{0\}$.
\end{thm}
\noindent The convergence in \eqref{eq17} follows from Lemma \ref{lem32} combined with standard bootstrap techniques as in \cite[Thm. 4.7]{li}.
\\
\indent Theorem \ref{mainthm15} is an adaptation to the context of initial data sets of a result of convergence for Ricci flow of asymptotically Euclidean metrics which also satisfy an integral pinching condition. This assumption has been introduced by \cite{chen}, and asks that, at the initial time,
\begin{equation}\label{pinchedineq}
\left(\int_M |\textup{Rm}_{g_0}|^\frac{n}2 \ dV_{g_0}\right)^\frac2{n}<\frac{c_n}{C_{\textup{Sob}}(g_0)},
\end{equation}
for a suitably small dimensional constant $c_n>0$, where $C_{\textup{Sob}}(g_0)$ is the Sobolev constant of $(M^n,g_0)$. Under this pinching assumption, Chen proves long time existence and convergence to $\R^n$ for the Ricci flow $g_t$ starting from the metric $g_0$. This eventually implies that $M^n$ is diffeomorphic to $\R^n$ under the pinching condition. We remark here that, as we will prove in Lemma \ref{Lemma19aux}, our assumptions in \eqref{smallfirstdfn} imply, for $\varepsilon$ suitably small, that also \eqref{pinchedineq} holds. Thus, we will always deal with manifolds diffeomorphic to $\R^n$. The assumption \eqref{pinchedineq} also prevents the formation of blow-ups of the curvature in the compact region of the asymptotically Euclidean manifold.  We also remark that Chen's approach has been generalized to complete Riemannian manifolds by Chau-Martens in \cite{chaumartens}. We highlight that a class of metric for which the Ricci flow exists immortally was already introduced in \cite{oliynykwoolgar1} and \cite{oliynykwoolgar2}, based on symmetry and topological assumptions which again prevented the formation of singularities. Moreover, in his Ricci flow proof of the positive mass theorem, Li \cite{li}, under the assumption of non-negative scalar curvature, elegantly overcomes the problems due to the fact that in the compact part of the manifold the curvature tensor is blowing up. The proof is restricted to the case $n=3$ since \textit{à-la Perelman} surgeries \cite{perelman} are needed in order to overcome this problem.\\
\indent The approach by Chen works in every dimension $n\geq3$, and, unlike the intent of \cite{li}, it is of course detached from any link with the Positive Mass Theorem, since no sign assumptions are required on the scalar curvature. In the more general setting on an initial data set, the Positive Mass Theorem states that, assuming the so called \textit{dominant energy condition},
\begin{equation}\label{DEC137}
0\leq \mu-|J|,
\end{equation}
for an initial data set $(M,g,K)$, the \textit{ADM-energy} of the system is bounded from below by the norm of the \textit{ADM-linear momentum}. In formulae, setting 
\begin{equation}\label{ADMenergy}
E\equiv E_{\textup{ADM}}=\lim_{R\to\infty} \frac{-R}{8\pi}\int_{\mathbb S_R}\left(\frac{\textup{Scal}_g}2 g-\textup{Ric}\right)(\nu_R,\nu_R) \ d\mu_R,
\end{equation}
and $\vec P=(P^1,...,P^n)\in\R^n$, where
\begin{equation*}
P^j:=\frac1{8\pi}\lim_{R\to\infty}\int_{\mathbb S_R} \sum_i \Pi_{ij}\nu^i \ d\mu_R,
\end{equation*}
and $\Pi$ is the \textit{conjugate momentum} defined by $\Pi=\left(\textup{tr}_g K\right)g-K$, the following inequality holds
\begin{equation}\label{EgeqP}
E\geq |\vec P|.
\end{equation}
For the ADM-quantities, we adopt the geometric definition of \cite{miaotam}. In the \textit{time-symmetric} case $K=0$, \eqref{EgeqP} reduces to the so called Riemannian-\textit{positive mass theorem}, first proved by Schoen-Yau \cite{schoenyauI} in dimension $n=3$. Later, Schoen-Yau also proved the spacetime case \cite{schoenyauII}, again in dimension $n=3$. Since the proof by Schoen-Yau, several researchers provided an alternative approach to the problem. In particular, for a non-exhaustive list of proofs of the time symmetric case, see \cite{witten}, \cite{huiskenilmanen}, \cite{li}, \cite{braykazaraskhuristern}, \cite{agostinianimazzierioronzio}. Moreover, recently, Brendle-Wang extended the proof of the Positive Mass Theorem, both in the Riemannian and spacetime case, to every dimension $n\geq 3$, see \cite{brendlewang1}, \cite{brendlewang2}. For the spacetime case, we also cite the work \cite{eichmairhuangleeschoen}.\\
\indent Together with the one in Theorem \ref{mainthm15}, we are also interested in studying a different type of stability, in a different norm, which is rather a \textit{topological stability} than an asymptotic one. Consider the map 
\begin{equation}
\Phi:(g,K)\mapsto \rho\equiv\Phi(g,K):=\mu-|J|.
\end{equation}
In the time-symmetric case, the map $\Phi$ is simply the scalar curvature map. Define the \textit{convex cone of non-negative integrable functions} as
\begin{equation}
\mathcal C:=\left\{\rho\in L^1(M,dV_g): \ \rho\geq 0\right\}.
\end{equation}
The Positive Mass Theorem is a statement for the initial data sets in the class $\Phi^{-1}(\mathcal C)$. If $(g,K)\in \Phi^{-1}(\mathcal C)$ we say that it is a \textit{dominant energy conditioned (DEC) initial data set}. The equilibrium point $(g_\textup{Eucl},0)$ of our flow is trivially a DEC initial data set. We consider the following distance 
\begin{equation}\label{distancecone}
\min_{f\in \mathcal C}\left\|\Phi(g,K)-f\right\|_{L^1(M,dV_g)}\equiv\int_M\Phi^-(g,K) \ dV_g,
\end{equation}
where $\Phi^-$ is the negative part of $\Phi$, that is $\Phi^-:=\max\{-\Phi,0\}\geq 0$. We remark that the minimum is attained by the function $f=\Phi^+:=\max\{\Phi,0\}$. Note that if $(g,K)\in \Phi^{-1}(\mathcal C)$, then this distance is zero.\\
\indent Recently, in the time-symmetric case, Ricci flow of Riemannian manifolds close to the Euclidean space with non-negative scalar curvature (in a certain weak sense) has been studied in \cite{burkhardt}. This is done in the context of low-regularity metrics. In fact, the closeness of $g_0$ to the Euclidean metric in \cite{burkhardt} is only in $C^0$. This is part of a series of papers which use Ricci flow to regularize $C^0$-metrics or low regularity metrics. We refer to \cite{simon},\cite{burkhardt2019}, \cite{burkhardt2020}, \cite{burkhardt2024} for more on this argument. See also \cite{antonellifogagnolonardullipozzetta}, \cite{benattifogagnolo} for relation between the $C^0$-metrics, ADM mass and isoperimetric inequality. Moreover, along the Ricci flow starting from non-negative scalar curvature, the distance from the cone $\mathcal{C}$ is identically zero thanks to the fact that Ricci flow preserves the non-negativity of the scalar curvature. In our setting, the flow we defined in \eqref{heateq14} does not preserve the DEC. However we prove the following topological stability result. Note the more restrictive assumptions on the number of derivatives $k_0$ and $h_0$.
\begin{thm}[Topological stability]\label{mainthm16}
Fix $n\geq 3$, $\delta\in \left(0,\frac{n-2}2\right)$ and $\sigma\geq 0$. There exist a $\varepsilon_0(n,\delta)>0$ and a universal constant $C>0$ such that the following holds. If $(M^n,g_0,K_0)$ satisfies \eqref{smallfirstdfn} with $\varepsilon<\varepsilon_0$, $k_0\geq 3$, $h_0\geq 1$, and 
\begin{equation}
\min_{f\in\mathcal C}\|\Phi(g_0,K_0)-f\|_{L^1(M,dV_{g_0})}\leq\sigma,
\end{equation}
then there exists a solution $(M^n,g_t,K_t)$ to the system \eqref{heateq14}, defined for every $t\in [0,\infty)$, converging to $(\R^n,g_\textup{Eucl},0)$ as $t\to\infty$ and such that 
\begin{equation}
\min_{f\in\mathcal C}\|\Phi(g_t,K_t)-f\|_{L^1(M,dV_{g_t})}\leq\sigma+C\varepsilon
\end{equation}
for every $t\in [0,\infty)$.
\end{thm}
%
%
%
%
%
%

%
%
%
\begin{figure}[ht]
\centering
\begin{tikzpicture}[
  scale=1.5,                                                            
  ax/.style    ={black, line width=0.6pt, -{Stealth[length=2.4mm]}},
  circ/.style  ={black, line width=0.7pt},
  cone/.style  ={black!55, line width=0.9pt},                          
  conefill/.style={fill=black!18, draw=none},                          
  asymA/.style ={black!55, line width=0.9pt, dash pattern=on 6pt off 3pt}, 
  asymB/.style ={black!55, line width=0.9pt, line cap=round,
                 dash pattern=on 0pt off 3pt},                          
  focus/.style ={black, line width=1.6pt, line cap=round},              
  pt/.style    ={circle, fill=black, draw=black, inner sep=0pt, minimum size=3.5pt},
  lead/.style  ={black!40, line width=0.5pt, dash pattern=on 3pt off 2pt,
                 -{Stealth[length=1.6mm]}, shorten >=2pt}               
]
  \def\zoom{2}       
  \def\thU{140}      
  \def\thL{218}      
  \def\conelen{3.4}  
  \def\epsr{0.55}    
  \def\Cc{1.2}       
  \pgfmathsetmacro{\sigd}{\Cc*\epsr}   
  \def\lamd{1.2}     
  \def\tm{1.1}       

  \pgfmathsetmacro{\trajP}{0.8*\epsr}                                    
  \pgfmathsetmacro{\trajA}{1.6*\sigd/\lamd}                              
  \pgfmathsetmacro{\trajD}{0.18*\sigd}                                   
  \pgfmathsetmacro{\trajB}{(\trajA*\trajP-\trajD)/(\trajP*\trajP)}
  \def\tmid{0.2}                                                         
  \pgfmathsetmacro{\dmid}{\tmid*(\trajA-\trajB*\tmid)}

  \begin{scope}
    \clip (-3.3,-3.0) rectangle (2.2,3.3);
    \begin{scope}[scale=\zoom]

      \path[conefill] (0,0) -- ({\conelen*cos(\thU)},{\conelen*sin(\thU)})
            arc[start angle=\thU, end angle=\thL, radius=\conelen] -- cycle;

      \draw[circ] (0,0) circle (\epsr);
      \draw[black, dashed, line width=0.6pt] (0,0) -- (35:\epsr)
            node[pos=0.6, above left, inner sep=1pt] {$\varepsilon$};

      \draw[cone] (0,0) -- ({\conelen*cos(\thU)},{\conelen*sin(\thU)});
      \draw[cone] (0,0) -- ({\conelen*cos(\thL)},{\conelen*sin(\thL)});

      \foreach \th/\sg in {\thU/1,\thL/-1}{
        \foreach \off/\sty in {\sigd/asymA, 2*\sigd/asymB}{
          \draw[\sty] plot[domain=0:\conelen, samples=60, smooth, variable=\t]
            ({\t*cos(\th)+\sg*(\off*\t/(\t+\lamd))*sin(\th)},
             {\t*sin(\th)-\sg*(\off*\t/(\t+\lamd))*cos(\th)});
        }
      }

      \pgfmathsetmacro{\gapA}{\sigd*\tm/(\tm+\lamd)}       
      \pgfmathsetmacro{\gapB}{2*\sigd*\tm/(\tm+\lamd)}     
      \pgfmathsetmacro{\tl}{\tm+0.45}
      \pgfmathsetmacro{\gapL}{\sigd*\tl/(\tl+\lamd)}       

      \draw[{Bar[width=2.2mm]}-{Bar[width=2.2mm]}, black, line width=0.5pt]
        ({\tm*cos(\thU)},{\tm*sin(\thU)}) --
        ({\tm*cos(\thU)+\gapA*sin(\thU)},{\tm*sin(\thU)-\gapA*cos(\thU)});
      \node[inner sep=0pt] at ({\tl*cos(\thU)+0.5*\gapL*sin(\thU)},{\tl*sin(\thU)-0.5*\gapL*cos(\thU)})
        {$\sigma$};

      \draw[{Bar[width=2.2mm]}-{Bar[width=2.2mm]}, black, line width=0.5pt]
        ({\tm*cos(\thL)},{\tm*sin(\thL)}) --
        ({\tm*cos(\thL)-\gapB*sin(\thL)},{\tm*sin(\thL)+\gapB*cos(\thL)});
      \node[anchor=north west, inner sep=1pt]
        at ({\tm*cos(\thL)-(\gapB+0.08)*sin(\thL)},{\tm*sin(\thL)+(\gapB+0.08)*cos(\thL)})
        {$\sigma+C\varepsilon$};

      \coordinate (P) at ({\trajP*cos(\thU)+\trajD*sin(\thU)},{\trajP*sin(\thU)-\trajD*cos(\thU)});
      \coordinate (Q) at ({\tmid*cos(\thU)+\dmid*sin(\thU)},{\tmid*sin(\thU)-\dmid*cos(\thU)});
      \draw[focus] plot[domain=\trajP:0, samples=30, smooth, variable=\t]
        ({\t*cos(\thU)+(\t*(\trajA-\trajB*\t))*sin(\thU)},
         {\t*sin(\thU)-(\t*(\trajA-\trajB*\t))*cos(\thU)});

      \node[pt] at (P) {};
      \node[pt] at (Q) {};
      \node[pt] at (0,0) {};
      \node[anchor=east, inner sep=1pt] (l0) at (-0.8,0.25) {$(g_0,K_0)$};
      \draw[lead] (l0.east) -- (P);
      \node[anchor=north west, inner sep=1pt] (le) at (0.5,-0.5) {$(g_{\textup{Eucl}},0)$};
      \draw[lead] (le.north west) -- (0,0);
      \node[anchor=south west, inner sep=1pt] (lt) at (0.5,0.9) {$(g_t,K_t)$};
      \draw[lead] (lt.south west) -- (Q);
      \node[anchor=center] at (-1.25,-0.4) {$\mathcal C$};   

    \end{scope}
  \end{scope}

  \draw[ax] (-3.3,0) -- (2.2,0)  node[right] {$g$};
  \draw[ax] (0,-3.0) -- (0,3.3)  node[above] {$K$};
\end{tikzpicture}
\caption{Trajectory of the heat flow $(g_t,K_t)$ of a small initial data set in the space of the pairs $(g,K)$, as described in Theorem \ref{mainthm16}.}
\label{fig:cono}
\end{figure}
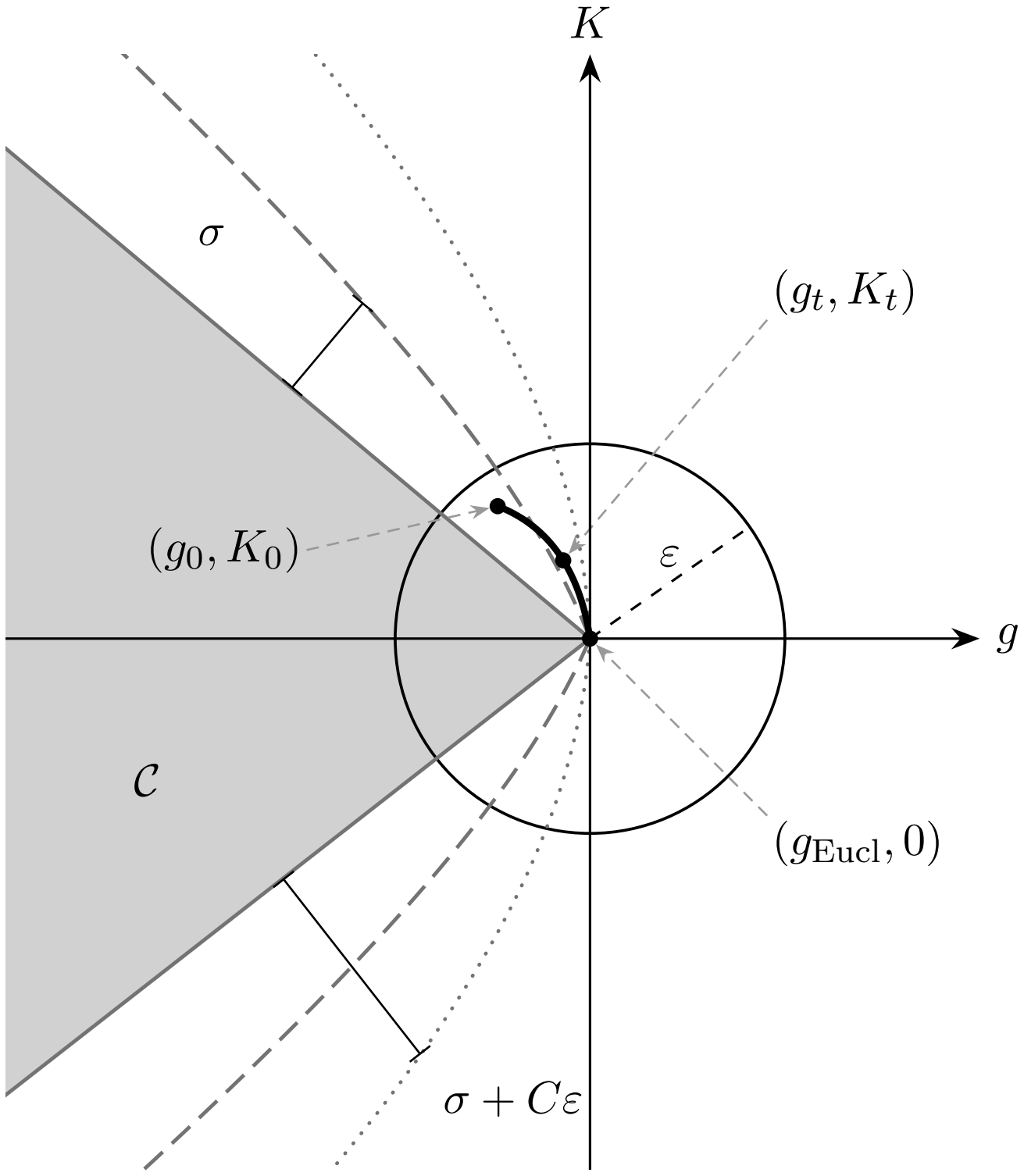
In other words, this means that, setting $\rho_0=\Phi(g_0,K_0)\equiv\mu_0-|J_0|$, with $\mu_0$ and $J_0$ the densities associated to $(g_0,K_0)$, and $\rho_t:=\Phi(g_t,K_t)\equiv \mu_t-|J_t|$, with $\mu_t$ and $|J_t|$ the quantities in \eqref{defmuJ05} computed for $g_t$, $K_t$, there exists a universal constant $C>0$ such that  
\begin{equation}\label{initial115}
\int_M \rho_0^- \ dV_{g_0}\leq\sigma,
\end{equation} 
implies  
\begin{equation}
\int_M \rho_t^- \ dV_t\leq \sigma+C\varepsilon
\end{equation}
for every $t\in [0,\infty)$, where $dV_t$ is the volume form for the metric $g_t$. Note that $\sigma=0$ corresponds to the choice of a DEC initial data set. In our opinion, the stability result could be adapted to a weaker regularity setting, in the spirit of \cite{burkhardt}. Further aspects in this sense will be investigated in a future work.\\
\indent Together with the stability results presented in Theorem \ref{mainthm15} and \ref{mainthm16}, the heat flow \eqref{heateq14} also has the property of preserving physically relevant quantities. In fact, it is well-known that the ADM-energy defined in \eqref{ADMenergy} is preserved along Ricci flow. We will show in Proposition \ref{prp39} that  along the flow \eqref{heateq14} also the ADM-linear momentum is preserved. See Section \ref{preservedquantities} for more detail. In particular the function 
\begin{equation}
t\mapsto E_\textup{ADM}(g_t)-\left|\vec P_\textup{ADM}(g_t,K_t)\right|
\end{equation}
is constant along the flow. This, combined with the interpretation of the ADM-quantities as obtained integrating the density, leads to the following Corollary. Note that, on the other hand, the hypothesis $\delta<\frac{n-2}2$ allows an asymptotically Euclidean manifold arbitrarily close (in the
sense of (1.4)) to the Euclidean space to have large mass. This implies that Theorem 1.2 is no longer true for the opposite cone of non-positive functions. In the time-symmetric case, by definition of ADM-energy a bound on $\int_M \rho^+ \ dV_{g_0}$ can be given in terms of the mass, provided the initial datum is suitably close to the Euclidean space, since 
\begin{equation}\label{instability}
C|E_\textup{ADM}|\leq \int_M \rho_0^+ \ dV_{g_0}+\int_M \rho_0^- \ dV_{g_0}+\textup{ \ lower order terms}.
\end{equation}
This implies that $\int_M\rho_0^+ \ dV_{g_0}$ has to be large, whenever the mass is large and the other terms are small. However, in the non time-symmetric case the analogue of \eqref{instability} also contains $\int_M |J_{g_0}| \ dV_{g_0}$ which is not a priori small. One can construct examples of small initial data sets with large mass such that $\vec P_{\textup{ADM}}=\vec 0$ and  $\mu_0\approx |J_{g_0}|$, so that $\int_M \rho_0^+ \ dV_{g_0}$ is close to zero but, for later times, $\int_M|J_t|\ dV_t\to 8\pi|\vec P_\textup{ADM}|=0$ while $\int_M \mu_t \ dV_t$ is almost preserved. By the analogue of \eqref{instability} for this case the quantity $\int_M \rho_t^+ \ dV_t$ is necessarily unstable along the flow, since it becomes of the order of the mass.
\begin{cor}\label{mainthm1} 
Fix $n\geq 3$, $\delta\in \left(0,\frac{n-2}2\right)$ and $\sigma\geq 0$. There exist a $\varepsilon_0(n,\delta)>0$ and a universal constant $C>0$ such that the following holds. If $(M^n,g_0,K_0)$ satisfies \eqref{smallfirstdfn} with $\varepsilon<\varepsilon_0$ and 
\begin{equation}
\min_{f\in\mathcal C}\|\Phi(g_0,K_0)-f\|_{L^1(M,dV_{g_0})}\leq\sigma,
\end{equation}
then there exists a solution $(M^n,g_t,K_t)$ to the system \eqref{heateq14}, defined for every $t\in [0,\infty)$, converging to $(\R^n,g_\textup{Eucl},0)$ as $t\to\infty$ and such that 
\begin{equation}
E_\textup{ADM}(g_t)-\left|\vec P_\textup{ADM}(g_t,K_t)\right|\geq -\sigma-C\varepsilon,
\end{equation}
for every $t\in [0,\infty)$. In particular, if $(M^n,g_0,K_0)$ satisfies the DEC, then 
\begin{equation}
E_\textup{ADM}(g_0)-\left|\vec P_\textup{ADM}(g_0,K_0)\right|\geq -C\varepsilon.
\end{equation}
\end{cor}
Note that this is somehow related to the positive mass theorem for low-regularity Riemannian metrics by Grant-Tassotti \cite{granttassotti}, despite our result is more qualitative than quantitative and it is also stability focused. We moreover highlight that while the whole paper is focused on studying the case of the system \eqref{defmuJ05}, one could apply analogous results considering the triple $(M,g,E)$, where $E$ is a vector field representing for example the electric vector field. Other examples of these triples have been recently studied by Mantegazza-Oronzio in \cite{mantegazzaoronzio}.\\
\\
\noindent \textbf{Structure of the paper.} The paper is structured as follows. In Section \ref{sectdefn} we give formal definitions of the concepts introduced above. In Section \ref{chenpinching} we review long time existence of Ricci flow on asymptotically flat manifolds. In Section \ref{sect3} we introduce the heat flow for an initial data set, and we study long time existence together with preservedness of the linear momentum. In Section \ref{sect4} we prove Theorem \ref{mainthm16}, while in the conclusive Section \ref{sect5} we prove Corollary \ref{mainthm1} .
\section*{Acknowledgements}
\ \ \ \ The author acknowledges support from the MUR Excellence Department Project MatMod@TOV, CUP E83C23000330006, awarded to the Department of Mathematics, University of Rome Tor Vergata, and from the MUR Prin 2022 Project "\textit{Contemporary perspectives on geometry and gravity}" CUP E53D23005750006. The author is a member of the group GNAMPA of INdAM (Istituto Nazionale di Alta Matematica).\\
\indent The author would like to thank Carlo Sinestrari for insightful comments on the initial draft of the manuscript.
\section{Notation and prerequisites}\label{sectdefn}
In the following, $(M^n,g,K)$ will always be an asymptotically Euclidean initial data set, of order $\frac{n-2}{2}+\delta$, with $\delta\in\left(0,\frac{n-2}2\right)$. We will indicate with $\textup{Rm}_{g}$ its curvature tensor, and with $\textup{Scal}_g$ its scalar curvature. Moreover, $dV_g$ will be its volume form. For a large radius $R>0$, we remark that the coordinate sphere $\mathbb S_R=\{x\in M\setminus B: \ r=R\}$ is well defined. We indicate with $\nu_R$ and $d\mu_R$ its normal unit vector and area form, respectively.\\
\indent We collect here some additional notations we will need throughout the paper. A crucial role is played by the Sobolev constant of the manifold. 
\begin{dfn} Let $(M^n,g)$ be an asymptotically Euclidean manifold of dimension $n$. We set 
\begin{equation}
0<C_\textup{Sob}(g):=\sup_{u\in W^{1,2}(M)}\frac{\|u\|_{L^{\frac{2n}{n-2}}(M,dV_g)}^2}{\|\nabla u\|_{L^2(M,dV_g)}^2}.
\end{equation}
\end{dfn}
Once the notation for the Sobolev constant is fixed, we can define pinched asymptotically Euclidean manifolds. 
\begin{dfn} Let $(M^n,g)$ be an asymptotically Euclidean manifold of dimension $n\geq 3$. We say that $(M^n,g)$ is $\alpha$-pinched, with $\alpha>0$, if 
\begin{equation}\label{pinchingchen}
\left(\int_M \left|\textup{Rm}_g\right|^\frac{n}2 \ dV_g\right)^\frac{2}n<\frac{\alpha}{C_\textup{Sob}(g)}.
\end{equation}
\end{dfn}
We give the following Definition. For simplicity, we will assume that $M^n\simeq \R^n$. One could ask that $M^n$ is diffeomorphic to $\R^n$ only outside a compact set, but in this case some assumptions on the metric $g$ on this compact set are required. In the following $\langle\cdot,\cdot\rangle_{\R^n}$ and $|\cdot|_{\R^n}$ are the metric and the associated norm in $\R^n$, respectively.
\begin{dfn}\label{definition11} Let $(M^n,g)$ a Riemannian manifold of dimension $n$, and consider a tensor $F$ of arbitrary dimension on $M$. Fix $\alpha\geq 0$. Then we set 
\begin{equation}
\|F\|_{L^\infty_{-\alpha}(M)}:=\sup_{M} r^{\alpha}|F|, \qquad \|F\|_{W^{1,\infty}_{-\alpha}(M)}:=\|F\|_{L^\infty_{-\alpha}(M)}+\|\nabla F\|_{L^\infty_{-\alpha-1}(M)},
\end{equation}
and we define $W^{k,\infty}$ recursively. We also simply write $L^\infty(M)$ instead of $L^\infty_0(M)$, and similarly for $W^{1,\infty}(M)$. We will also write $L^p(M)$ for the usual definition of Lebesgue spaces.
\end{dfn}
\begin{dfn}\label{dfn18close} Fix $k_0\geq 0$. Let $(M^n,g)$ be a Riemannian metric of dimension $n\geq 3$. Assume that there exists a diffeomorphism $\vec x:M\to \R^n$. Let $r:M\to [0,\infty)$ be a smooth function such that $r=|\vec x|_{\R^n}$ for every $|\vec x|\geq 2$, and $r\geq 1$ everywhere. We say that $(M^n,g)$ is $\varepsilon$-\textit{close} to $\R^n$, with $\varepsilon\in (0,\frac12)$, if, setting $g_\textup{Eucl}=\left(\vec x\right)^*\langle\cdot,\cdot\rangle_{\R^n}$,
\begin{equation}
\|g-g_\textup{Eucl}\|_{W^{k,\infty}_{-\frac{n-2}{2}-\delta}(M)}<\varepsilon,
\end{equation}
for every $0\leq k\leq k_0$ integer.
\end{dfn}
\begin{lem}\label{Lemma19aux} Let $(M^n,g)$ be $\varepsilon$-\textit{close} to $\R^n$. Then
\begin{enumerate}[label=\textup{(\roman*)}]
\item $(1-\varepsilon)^\frac{n}2d\vec x\leq dV_g\leq (1+\varepsilon)^\frac{n}2d\vec x$;
\item For every $p\in M$ and $\rho\geq 1$,
\begin{equation}\label{volumeratio116}
\left(\frac{1-\varepsilon}{1+\varepsilon}\right)^\frac{n}2\leq \frac{\textup{Vol}_g(B_g(p,\rho))}{\omega_n\rho^n}\leq \left(\frac{1+\varepsilon}{1-\varepsilon}\right)^\frac{n}2;
\end{equation}
\item $C_\textup{Sob}(\R^n)\leq C_\textup{Sob}(g)\leq \left(\frac{1+\varepsilon}{1-\varepsilon}\right)^\frac{n}2C_\textup{Sob}(\R^n)\leq 3^\frac{n}2C_\textup{Sob}(\R^n)$;
\item For every $\alpha>n$, there exists $C(n,\alpha)>0$, independent of $(M,g)$, such that
\begin{equation*}
\int_M r^{-\alpha} \ dV_g\leq C(n,\alpha).
\end{equation*}
\end{enumerate}
\end{lem}
\begin{proof}
Since $\vec x$ is a diffeomorphism, $d\vec x$ is globally defined. Point (i) follows from the definition $dV_g=\sqrt{\det\left(g_{ij}\right)}$ and the fact that $r\geq1$.\\
\indent We now prove (ii). For every $p\in M$, by point (i) we have that 
\begin{equation*}
\mathbb B\left(p,\frac{\rho}{\sqrt{1+\varepsilon}}\right)\subset B_g(p,\rho)\subset \mathbb B\left(p,\frac{\rho}{\sqrt{1-\varepsilon}}\right),
\end{equation*}
where $\mathbb B(p,\rho')$ is a Euclidean ball. Thus (ii) follows from point (i).\\
\indent We prove (iii). The fact that $C_\textup{Sob}(g)\geq C_\textup{Sob}(\R^n)$ is a well-known fact. On the other hand, we estimate 
\begin{equation*}
\int_M |\nabla u|^2 \ dV_g\geq\frac{(1-\varepsilon)^\frac{n}2}{1+\varepsilon}\int_{\R^n}|\nabla_\textup{Eucl}u|^2 \ d\vec x,
\end{equation*}
using (i) and the fact that $|\nabla u|^2\geq (1+\varepsilon)^{-1}|\nabla_\textup{Eucl}u|$. The upper bound then follows from the definition
\begin{equation*}
C_\textup{Sob}(\R^n)=\sup_{u\not\equiv 0}\frac{\|u\|_{L^\frac{2n}{n-2}(\R^n,d\vec x)}^2}{\|\nabla_\textup{Eucl}u\|_{L^2(\R^n,d\vec x)}^2}.
\end{equation*}
\indent Point (iv) directly follows from the definition of $r$ in Definition \ref{dfn18close}.
\end{proof}
\begin{lem}\label{smallimpliespinched} 
Let $n\geq 3$ and fix $\alpha>0$. There exists $\varepsilon_0=\varepsilon_0(n,\alpha)$ such that if $(M^n,g)$ is $\varepsilon$-close to $\R^n$ with $\varepsilon<\varepsilon_0,$ then 
\begin{equation*}
\left(\int_M \left|\textup{Rm}_g\right|^\frac{n}2 \ dV_g\right)^\frac{2}n<\frac{\alpha}{C_\textup{Sob}(g)}.
\end{equation*}
\end{lem}
\begin{proof}Set 
\begin{equation*}
\varepsilon_0:=\min\left\{\left(\frac{\alpha}{3^\frac{n}2\Omega_nC_\textup{Sob}(\R^n)}\right)^\frac2{n},\frac12\right\},
\end{equation*}
where $\displaystyle \Omega_n:=C\left(n,\frac{n(n+2)}{4}\right)$, the constant in Lemma \ref{Lemma19aux}, (iv). By Definition \ref{dfn18close} and \ref{Lemma19aux}, we have 
\begin{equation}\label{218}
\int_{M} |\textup{Rm}_{g}|^{\frac{n}2} \ dV_{g}\leq \varepsilon^{\frac{n}2} \int_M \frac{dV_{g}}{r^\frac{n(n+2)}{4}}\leq \Omega_n\varepsilon^{\frac{n}2}<\frac{\alpha}{3^\frac{n}2C_\textup{Sob}(\R^n)}<\frac{\alpha}{C_\textup{Sob}(g)},
\end{equation}
provided $\varepsilon<\varepsilon_0$.
\end{proof}
We conclude the Section with a formal definition of small initial data sets.
\begin{dfn}\label{dfnasflids} Fix $h_0\geq 0$. An asymptotically Euclidean initial data set $(M^n,g_0,K_0)$ of order $\frac{n-2}{2}+\delta$, for some $\delta\in (0,\frac{n-2}2)$, similarly to Definition \ref{dfn18close} is $\varepsilon$-small if 
\begin{equation*}
\left\|g_0-g_{\textup{Eucl}}\right\|_{W^{k,\infty}_{-\frac{n-2}2-\delta}(M)}<\varepsilon, \qquad \left\|K_{0}\right\|_{W^{h,\infty}_{-\frac{n}{2}-\delta}(M)}<\varepsilon,
\end{equation*}
for every $0\leq h\leq h_0$ integer.
\end{dfn}
\section{Ricci flow of small asymptotically Euclidean manifolds}\label{chenpinching}
The system in equation \eqref{heateq14} consists in the Ricci flow coupled with the heat equation for the spacetime second fundamental form. The coupling is only in one direction, since solving \eqref{eqricci} requires first of all solving the Ricci flow and then the equation for $K_t$.
\subsection{The Hamilton-Ricci flow} The Hamilton-Ricci flow plays the role of a sort of heat equation for the family of metrics $\{g_t\}_{t\in[0,T)}$, 
\begin{equation}\label{hamiltonricciflow}
\frac{\partial g}{\partial t}=-2\textup{Ric}_{g_t},
\end{equation}
for some maximal time $T\leq \infty$. For the properties, the evolution equations and the short time existence of the Ricci flow we refer the reader to the non-exhaustive list of references \cite{topping}, \cite{chow}, \cite{hamilton82}. In the following, for sake of brevity we will indicate the Riemannian curvature tensor of $g_t$, i.e. $\textup{Rm}_{g_t}$, as $\textup{Rm}_t$. We will adopt this notation especially in the proofs. We recall that, along this flow, the curvature tensor satisfies the inequality 
\begin{equation}\label{evRm}
\frac{\partial}{\partial t}|\textup{Rm}_t|^2\leq \Delta|\textup{Rm}_t|^2-2|\nabla\textup{Rm}_t|^2+16|\textup{Rm}_t|^3.
\end{equation}
Moreover, the evolution for the derivative of the curvature is given by
\begin{equation}\label{evdercovcur}
\frac{\partial}{\partial t}|\nabla \textup{Rm}_t|^2\leq \Delta |\nabla \textup{Rm}_t|^2-2|\nabla^2\textup{Rm}_t|^2+C|\nabla\textup{Rm}_t|^2|\textup{Rm}_t|.
\end{equation}
The scalar curvature satisfies the identity
\begin{equation}\label{scalcurvev}
\frac{\partial}{\partial t}\textup{Scal}_{g_t}=\Delta \textup{Scal}_{g_t}+2|\textup{Ric}_{g_t}|^2\geq \Delta\textup{Scal}_{g_t}.
\end{equation}
\subsection{Ricci flow on asymptotically flat manifolds} In this note we consider complete asymptotically Euclidean manifolds, which are non-compact. The first result on existence of Ricci flow in the non-compact setting goes back to \cite{shi}. See also \cite{oliynykwoolgar1} and \cite{oliynykwoolgar2} for more on Ricci flow on asymptotically Euclidean manifolds. More details are also contained in the Introduction (Section \ref{sect1}).\\
\indent In general dimension $n\geq 3$, \cite{chen} proved long time existence and convergence of Ricci flow under an \textit{integral pinching condition}. Under this condition, the asymptotically flat manifold is necessary diffeomorphic to $\R^n$. We briefly recall the main result in \cite{chen}.
\begin{thm}[Theorem A, \cite{chen}]\label{thm25} Let $(M^n,g_0)$ be an asymptotically flat manifold of dimension $n\geq 3$ and order $\delta>0$. There exists a constant $c_n>0$ such that if
\begin{equation*}
\left(\int_M \left|\textup{Rm}_{g_0}\right|^\frac{n}2 \ dV_{g_0}\right)^\frac2n<\frac{c_n}{C_\textup{Sob}(g_0)},
\end{equation*}
then the Ricci flow $g_t$ with initial condition $g_0$ exists for every $t\in [0,\infty)$ and converges to the flat $\R^n$. In particular, 
\begin{equation}\label{ineqreproof214}
\int_M \left|\textup{Rm}_{g_t}\right|^\frac{n}2 \ dV_{g_t}\leq \int_M \left|\textup{Rm}_{g_0}\right|^\frac{n}2 \ dV_{g_0},
\end{equation}
for every $t\in[0,\infty)$. As a consequence, $(M^n,g_0)$ is diffeomerphic to $\R^n$.
\end{thm}
\subsection{Small asymptotically Euclidean manifolds} At the light of Lemma \ref{smallimpliespinched}, we have that if $(M^n,g_0)$ satisfies Definition \ref{dfn18close} then, by Theorem \ref{thm25}, the Ricci flow $g_t$ exists for every $t\in [0,\infty)$. In this Section, we reproof inequality \eqref{ineqreproof214} by improving the time-decay of the curvature tensor using the $\varepsilon$-closeness assumption to the Euclidean space. The proof is based on the techniques used in \cite{chen}.
\begin{lem}\label{chenepsilondecay} Let $(M,g_0)$ be an asymptotically Euclidean manifold, with Sobolev constant $C_\textup{Sob}(g_0)>0$. There exists $\varepsilon_0=\varepsilon_0(n)>0$ such that if $(M,g_0)$ is $\varepsilon$-close to the Euclidean space with $\varepsilon<\varepsilon_0$ then the solution $g_t$ solution of \eqref{hamiltonricciflow} exists for every $t\in[0,\infty)$ and there exists a function $\alpha_n(\varepsilon)$ such that 
\begin{equation}\label{ineqRmt}
|\textup{Rm}_t|\leq \frac{\alpha_n(\varepsilon)
}{1+t}, \qquad \lim_{\varepsilon\to0}\alpha_n=0,
\end{equation}
for every $t\in [0,\infty)$.
\end{lem}
\begin{proof}
In the following proof, let $c_n>0$ be as in Theorem \ref{thm25}. Set $\alpha=c_n$ in Lemma \ref{smallimpliespinched}, and 
$\varepsilon<\varepsilon_0$. By Theorem \ref{thm25}, $g_t$ exists for every $t\in[0,\infty)$ and \eqref{218} continues to be true for every $t\in [0,\infty)$.\\
\indent As in \cite{chen}, define the auxiliary function $B_\eta^2(t):=|\textup{Rm}_t|^2+u_\eta^2(t)$, where $u_\eta>0$ is the solution to the heat equation $\partial_t u_{\eta}=\Delta u_\eta$ with $u_{\eta,0}=\eta r^{-\frac{n+2}2-\delta}$ for $r\geq 1$, and $0<u_{\eta,0}<2\eta<\varepsilon$ on the compact set $B$. Combining \eqref{evRm} with the definition of $B_\eta^2$, we have the inequality
\begin{equation}\label{ineqBvar}
\partial_t B_\eta^2\leq \Delta B_\eta^2-2|\nabla B_\eta|^2+16 B_\eta^3.
\end{equation}
Then, for every $\alpha\geq \frac34$ there exists $C_\alpha>0$ such that 
\begin{equation}\label{ineqCalpha}
\frac{d}{dt}\int_M B_\eta^{2\alpha} \ dV_t\leq -C_\alpha\int_M |\nabla B_\eta^\alpha|^2 \ dV_t+C_\alpha\int_M B_\eta^{2\alpha+1} \ dV_t.
\end{equation}
Note that inequality \eqref{ineqBvar} implies a bound for $t\in [0,1]$. In fact, choosing $F(b):=16 b^\frac32$ for $b\geq 0$ and applying \cite[Theorem 3.1.1]{topping}, since $B_\eta^2(0)\leq 2\varepsilon^2$,
\begin{equation}\label{remarkboundedness}
B_\eta^2\leq \frac{1}{\left((\sqrt2 \varepsilon)^{-1}-8t\right)^2}=\frac{2\varepsilon^2}{\left(1-8\sqrt2\varepsilon t\right)^2}\leq 8\varepsilon^2,
\end{equation}
for every $t\in [0,1]$, if $\varepsilon\leq \frac1{16\sqrt 2}$. Choosing $\alpha=\frac{n}4$ in \eqref{ineqCalpha}, we get
\begin{equation}\label{eq73}
\begin{aligned}
\frac{d}{dt}\int_M B_\eta^{\frac{n}2} \ dV_t &\leq -C_\alpha\int_M \left|\nabla B_\eta^{\frac{n}4}\right|^2 \ dV_t+C_\alpha\int_M B_\eta^{{\frac{n}2}+1} \ dV_t\\
& \leq -C_\alpha\int_M \left|\nabla B_\eta^{\frac{n}4}\right|^2 \ dV_t+C_\alpha\left(\int_M B_\eta^{\frac{n}2} \ dV_t\right)^\frac{2}{n}\left(\int_M B_\eta^{\frac{n}{4}\frac{2n}{n-2}}\right)^{\frac{n-2}{n}},
\end{aligned}
\end{equation}
also using H\"older's inequality. By Sobolev's inequality along the Ricci flow \cite[Thm. C]{chen}, we find
\begin{equation*}
-\int_M \left|\nabla B_\eta^{\frac{n}4}\right|^2 \ dV_t\leq -\frac1{A_{g_0}}\left(\int_M B_\eta^{\frac{n}{4}\frac{2n}{n-2}}\right)^{\frac{n-2}{n}}+\int_M \textup{Scal}_t^+B_\eta^{\frac{n}2} \ dV_t,
\end{equation*}
where $A_{g_0}=c_nC_{\textup{Sob}}(g_0)>0$. Since $|\textup{Scal}_t^+|\leq |\textup{Rm}_t|\leq B_\eta$, we find 
\begin{equation*}
\frac{d}{dt}\int_M B_\eta^{\frac{n}2} \ dV_t \leq -\frac{C_\alpha}{A_{g_0}}\left(\int_M B_\eta^{\frac{n}{4}\frac{2n}{n-2}}\right)^{\frac{n-2}{n}}+C_\alpha'\left(\int_M B_\eta^{\frac{n}2} \ dV_t\right)^\frac{2}{n}\left(\int_M B_\eta^{\frac{n}{4}\frac{2n}{n-2}}\right)^{\frac{n-2}{n}}.
\end{equation*}
Combining \eqref{218} with a suitably choice of $\eta>0$ so that also $\int_M B_\eta^\frac{n}{2} \ dV_0<\varepsilon$, and choosing 
\begin{equation*}
\varepsilon^\frac{2}{n}<\frac{c'_n}{2C_\textup{Sob}(\R^n)}\leq \frac{c'_n}{C_{\textup{Sob}}(g_0)}=\frac{C_\alpha}{2C_\alpha' A_{g_0}},
\end{equation*}
we then end with 
\begin{equation*}
\int_M B_\eta^\frac{n}{2} \ dV_{g_t}\leq \int_M B_\eta^\frac{n}{2} \ dV_{g_0}
\end{equation*}
for every $t\in [0,\infty)$, and thus sending $\eta\to 0$ we also have
and thus also 
\begin{equation}\label{eq77}
\int_M |\textup{Rm}_{g_t}|^\frac{n}{2} \ dV_{g_t}<\varepsilon,
\end{equation}
for every $t\in [0,\infty)$. As a consequence, \cite[Lemma 4.4]{chen} also implies that 
\begin{equation}\label{controlBeps}
\frac{d}{dt}\int_M B_\eta^{\frac{n}2\frac{n}{n-2}} \ dV_t\leq0.
\end{equation}
Choosing $q=\frac{n}2\frac{n}{n-2}$, using \eqref{controlBeps}, one can show that $\|B_\eta\|_{L^q(M, dV_t)}$ is uniformly bounded, concluding as in \cite[Prop. 4.5]{chen}. We also refer to the integral estimates of \cite{deaneyang}. Note also that \eqref{eq73} and \eqref{eq77} imply that 
\begin{equation*}
\frac{d}{dt}\int_M B_\eta^{\frac{n}2} \ dV_t \leq -\frac{c_n}{C_\textup{Sob}(g_0)}\left(\int_M B_\eta^{\frac{n}{4}\frac{2n}{n-2}}\right)^{\frac{n-2}{n}}\leq -C_n\left(\int_M B_\eta^{\frac{n}{4}\frac{2n}{n-2}}\right)^{\frac{n-2}{n}}.
\end{equation*}
Thus, integrating we get
\begin{equation*}
\begin{aligned}
\int_0^\infty\left(\int_M B_\eta^{\frac{n}{4}\frac{2n}{n-2}}\right)^{\frac{n-2}{n}} \ dt&\leq C_n^{-1}\left(\int_M B_\eta^\frac{n}{2} \ dV_0-\lim_{t\to\infty}\int_M B_\eta^\frac{n}2 \ dV_t\right)\\
&\leq C_n^{-1}\varepsilon.
\end{aligned}
\end{equation*}
Since moreover $\|B_\eta\|_{L^q(M,dV_t)}$ is monotonic non-increasing by \eqref{controlBeps}, we find, for every $T\geq 0$,
\begin{equation*}
\begin{aligned}
T\left(\int_M B_\eta^{\frac{n}4\frac{2n}{n-2}}dV_{2T}\right)^{\frac{n-2}{n}}&\leq \int_T^{2T}\left(\int_M B_\eta^{\frac{n}4\frac{2n}{n-2}}dV_{t}\right)^{\frac{n-2}{n}} \ dt\\
&\leq \int_0^{\infty}\left(\int_M B_\eta^{\frac{n}4\frac{2n}{n-2}}dV_{t}\right)^{\frac{n-2}{n}} \ dt\leq C_n^{-1}\varepsilon.
\end{aligned}
\end{equation*}
Thus 
\begin{equation*}
t\left(\int_M B_\eta^{\frac{n}4\frac{2n}{n-2}}dV_{t}\right)^{\frac{n-2}{n}}\leq 2C_n^{-1}\varepsilon,
\end{equation*}
for every $t\geq 0$. With a different notation, 
\begin{equation}
\|B_\eta\|_{L^q(M,dV_t)}\leq \left(2C_n^{-1}\varepsilon t^{-1}\right)^\frac{2}{n}=\left(\lambda t^{-1}\right)^\frac{2}{n}
\end{equation}
for every $t\in (0,\infty)$, with $\lambda:=2C_n^{-1}\varepsilon$. Thus the proof of \cite[Prop. 4.8]{chen} implies 
\begin{equation}\label{decaytB}
\sup_M\left|B_\eta(t)\right|^2\leq \left(C_\textup{Sob}(g_0)\right)^\gamma\lambda^{\frac4{n}}t^{-2},
\end{equation}
for every $t>0$ and the right choice of the exponent $\gamma>0$. By the assumption on $(M,g_0)$ we have $C_\textup{Sob}(g_0)^\gamma\leq C_n$. We conclude that, for every $t\geq 0$, 
\begin{equation*}
(1+t)|B_\eta(t)|\leq \max\{2\sqrt2 \varepsilon,C_n\varepsilon^\frac{2}{n}\}+C_n\varepsilon^{\frac2{n}},
\end{equation*}
combining \eqref{decaytB} for $t\geq 1$ with \eqref{remarkboundedness}. Letting $\eta\to 0$, this implies the thesis.
\end{proof}
In the following, $C>0$ will always be a universal constant, that is, a constant depending only on universal parameters and the dimension. It is clarified by the proof of the following Proposition. We underline in advance that the following proofs will do largely use of the maximum principle. Since we are on a non-compact manifold, we will always refer to the version \cite[Thm. 2.1]{li} of the maximum principle.
\begin{prp}\label{prp28}
Let $(M^n,g_0)$ be $\varepsilon$-close to $\R^n$, as in Definition \ref{dfn18close}. There exist $\varepsilon_0=\varepsilon_0\left(n,\delta\right)>0$, a universal constant $C>0$ and an exponent $\delta_0>0$ such that if $\varepsilon<\varepsilon_0$ then the Ricci flow $(M^n,g_t)$  with initial condition $g_0$ exists for every $t\in [0,\infty)$, converges to the flat $\R^n$ and satisfies the estimate
\begin{equation}\label{decayRmt}
\left|\textup{Rm}_{g_t}\right|\leq \frac{C\varepsilon}{(1+t)^{\frac{n+2}4+\frac{\delta_0}2}},
\end{equation}
for every $t\in [0,\infty)$.
\end{prp}
\begin{proof} Choose for the moment $\varepsilon$ as in Lemma \ref{chenepsilondecay} and suppose $\varepsilon<\varepsilon_0$. Following \cite[Proof of Prop. 4.10]{chen}, we get that if $u$ is a positive solution of $\partial_t u=\Delta u$ and $p\geq 1$, then 
\begin{equation}\label{pineq424}
\begin{aligned}
\frac{d}{dt}\int_M u^p\leq &-\frac{4(p-1)}{A_{g_0} p}\left(\int_M u^{\frac{p}2\frac{2n}{n-2}} \ dV_{g_t}\right)^\frac{n-2}{n}\\
&+\left(\int_M |\textup{Rm}_t|^\frac{n}2\right)^\frac2{n}\left(\int_M u^{\frac{p}2\frac{2n}{n-2}} \ dV_{g_t}\right)^\frac{n-2}{n},
\end{aligned}
\end{equation}
where again $A_{g_0}=c_nC_\textup{Sob}(g_0)$. If we choose $p\in \left(\frac{n}{\frac{n+2}{2}+\delta},\frac{n}2\right)$ fixed but arbitrary, we find 
\begin{equation}
\frac{p-1}p>\frac12-\frac{1+\delta}{n}>0,
\end{equation}
since $\delta<\frac{n-2}{2}$. Choosing then $\varepsilon_0$ also such that
\begin{equation}
\varepsilon_0<\frac{4}{2c_nC_\textup{Sob}(\R^n)}\left(\frac12-\frac{1+\delta}{n}\right)\leq\frac{4}{A_{g_0}}\left(\frac12-\frac{1+\delta}{n}\right),
\end{equation}
using that the pinching is preserved as in \eqref{eq77}, we end with
\begin{equation*}
\frac{d}{dt}\int_M u^p\leq0.
\end{equation*}
Combining this with the proof of \cite[Thm. 4.4]{li}, we get
\begin{equation*}
u(x,t)\leq C(1+t)^{-\frac{n}{2p}+\frac{C_n\alpha_n}{p}},
\end{equation*}
for some universal constant $C>0$, where we also used that $|\textup{Rm}_t|\leq \alpha_n(1+t)^{-1}$ by Lemma \ref{chenepsilondecay}. Note that the constant $C>0$ is the one in \cite[Eq. (109)]{li}, which arises from volume ratio assumption \eqref{volumeratio116}, since 
\begin{equation}
\left(\frac{1-\varepsilon}{1+\varepsilon}\right)^\frac{n}{2}\geq1-n\varepsilon,
\end{equation}
the bound on the volume and the fact that in the Harnack inequality \cite[Eq. (99)]{li} the constant $c_1$ can be chosen only depending on the dimension if the curvature is small for every positive time as in our case. If $\varepsilon$ is possibly smaller depending on $C_n$, $n$ and $\delta$, since $p\in \left(\frac{n}{\frac{n+2}{2}+\delta},\frac{n}2\right)$ is arbitrary, proceeding as in \cite[Thm. 4.4]{li}, sending $p\searrow \frac{n}{\frac{n+2}2+\delta}$, we obtain that there exists $\delta_0'>0$ such that 
\begin{equation}\label{ineq422}
\left|u(x,t)\right|\leq \frac{C}{(1+t)^{\frac{n+2}4+\frac{\delta_0'}2}}.
\end{equation}
Now, at the initial time we have
\begin{equation*}
\frac{|\textup{Rm}|(x,0)}{u(x,0)}\leq \|\textup{Rm}_0\|_{L^\infty_{-\frac{n+2}{2}-\delta}}.
\end{equation*}
Thus, the function $w(x,t):=\frac{|\textup{Rm}|}{u}(x,t)$ satisfies $w(x,0)\leq \|\textup{Rm}_0\|_{L^\infty_{-\frac{n+2}{2}-\delta}}$ and 
\begin{equation*}
\left(\partial_t -\Delta\right)w\leq X\cdot\nabla w+8|\textup{Rm}|w,
\end{equation*}
where $X=\frac2{u}\nabla u$. Since $|\textup{Rm}_t|\leq \frac{\alpha_n}{1+t}$, using the maximum principle we get 
\begin{equation*}
w(x,t)\leq w(x,0)(1+t)^{C_n\alpha_n}\leq \|\textup{Rm}_0\|_{L^\infty_{-\frac{n+2}2-\delta}}(1+t)^{C_n\alpha_n}.
\end{equation*}
For $\varepsilon$ suitably small with respect to $\delta$, $C$ and $n$ we have the inequality
\begin{equation*}
\left|\textup{Rm}_t\right|\leq \frac{C\varepsilon}{(1+t)^{\frac{n+2}4+\frac{\delta_0}2}}.
\end{equation*}
\end{proof}
This decay can be bootstrapped to $\nabla^k\textup{Rm}$ for every $k\geq 1$. Since the proof is identical to that in \cite{li}, we collect this result in Lemma \ref{nablaklemma} without a proof.
\section{Heat flow for initial data sets}\label{sect3}
After having reviewed long time existence of Ricci flow in the case of small asymptotically flat manifolds, we focus in this Section on a heat starting from small initial data sets. We will continue to denote by $(M^n,g_0,K_{0})$ the initial datum of this flow, and $g_t$ will be solution of the Ricci flow with initial datum $g_0$. In general, we will add the subscript $t$ to this notation in order to indicate the evolution of the initial datum, i.e. $(M^n,g_t,K_t)$ will be the evolving initial data set.
\subsection{The heat flow} We will always assume in the following that $(M^n,g_t,K_t)$ is a solution of the system 
\begin{equation}\label{eqricci}
\displaystyle\frac{\partial g_t}{\partial t}=-2\textup{Ric}_{g_t}, \qquad 
\displaystyle\frac{\partial K_t}{\partial t}=\Delta_\mathcal L K_t,
\end{equation}
with initial datum $(M^n,g_0,K_0)$, where $\Delta_\mathcal L$ is the Hodge-DeRham-Lichnerowicz (HDRL) Laplacian acting on bilinear forms. Short time existence follows from the usual arguments for the Ricci flow and by standard parabolic theory for the heat equation for $K_t$, as briefly sketched in Section \ref{shorttimeK_t}, where we will also study long time existence. We focus here on the structure of the evolutive equation. We remark that the HDRL Laplacian can be written explicitly as 
\begin{equation*}
\Delta_L=\Delta_g+\mathcal T_g,
\end{equation*}
where $\Delta_g$ is the Laplace-Beltrami operator for functions and $\mathcal T_g$ acts on coordinate as 
\begin{equation*}
\mathcal T_{ab}^{ik}:=-\textup{Ric}_a^i\delta_b^k-\textup{Ric}_b^k\delta_a^i+2\textup{Rm}_{ab}^{ik}.
\end{equation*}
See \cite{carforamarzuoli} for more on the HDR Laplacian. Using this definition, the second equation in the system \eqref{eqricci} can be written in coordinates as 
\begin{equation}\label{evK}
\partial_t K_{ab}=\Delta K_{ab}+\mathcal T_{ab}^{ik}K_{ik},
\end{equation}
where $\Delta=\Delta_{g_t}$ and $\mathcal T_{g_t}$ depends on $t$ through $\textup{Rm}_t$. With an abuse of notation, equation \eqref{evK} can also be written as 
\begin{equation*}
\partial_t K=\Delta K+\textup{Rm}*K,
\end{equation*}
where $*$ indicates the $*$-notation by Hamilton, see \cite[Section 13]{hamilton82}. 
\subsection{Evolution equations} 
We focus on the evolution equation satisfied by $K_t$ and its derivative. With $\textup{tr}(K_t)$ we briefly indicate the trace of $K_t$ with respect to the metric $g_t$.
\begin{lem}\label{lemma21i}
Let $(M,g_t,K_t)$ be a solution to equation \eqref{eqricci}. Then, there exists a universal constant $C>0$ such that
\begin{enumerate}[label=\textup{(\roman*)}]
\item $\partial_t|K_t|^2\leq \Delta |K_t|^2-2|\nabla K_t|^2+C|\textup{Rm}_t||K_t|^2$;
\item $\partial_t|\nabla K_t|^2 \leq \Delta|\nabla K_t|^2-2|\nabla^2K_t|^2+C|\textup{Rm}_t||K_t|^2+C|\nabla\textup{Rm}_t||K_t||\nabla K_t|$;
\item $\partial_t\left(\textup{tr}(K_t)\right)^2\leq \Delta\left(\textup{tr}(K_t)\right)^2-2\left|\nabla\textup{tr}(K_t)\right|^2+C|\textup{Rm}_t||K_t||\textup{tr}(K_t)|$;
\item $\partial_t\left(\nabla\cdot K_t\right)_b=\Delta\left(\nabla \cdot K_t\right)_b+\textup{Rm}_t*\nabla K_t+\nabla\textup{Rm}_t*K_t$.
\end{enumerate}
\end{lem}
\begin{proof} The evolution for $|K|^2$ gives
\begin{equation*}
\begin{aligned}
\partial_t |K|^2&=\partial_t \left(g^{a\alpha}g^{b\beta}K_{ab}K_{\alpha\beta}\right)=4\textup{Ric}^{a\alpha}g^{b\beta}K_{ab}K_{\alpha\beta}+g^{a\alpha}g^{b\beta}\partial_t K_{ab}K_{\alpha\beta}\\
&= 4\textup{Ric}^{a\alpha}g^{b\beta}K_{ab}K_{\alpha\beta}+g^{a\alpha}g^{b\beta}\Delta K_{ab}K_{\alpha\beta}+g^{a\alpha}g^{b\beta}\mathcal T_{ab}^{ik}K_{ik}K_{\alpha\beta}
\\
&=4\textup{Ric}^{a\alpha}g^{b\beta}K_{ab}K_{\alpha\beta}+\Delta |K|^2-2|\nabla K|^2+g^{a\alpha}g^{b\beta}\mathcal T_{ab}^{ik}K_{ik}K_{\alpha\beta}.
\end{aligned}
\end{equation*}
This implies that
\begin{equation*}
\partial_t|K|^2\leq \Delta |K|^2-2|\nabla K|^2+C|\textup{Rm}||K|^2.
\end{equation*}
We deduce a similar estimate for $|\nabla K|^2$. At first, we observe that 
\begin{equation*}
\begin{aligned}
\partial_t \nabla_jK_{ab}&=\nabla_j\left(\partial_t K_{ab}\right)=\nabla_j\left(\Delta K_{ab}+\mathcal T_{ab}^{ik}K_{ik}\right)
\\
&=\nabla_j\Delta K_{ab}+\nabla_j\mathcal T_{ab}^{ik}K_{ik}+\mathcal T_{ab}^{ik}\nabla_j K_{ik}
\end{aligned}.
\end{equation*}
Since $\left|\nabla \mathcal T\right|\leq C|\nabla \textup{Rm}|$, we have the desired inequality deriving $|\nabla K|^2=g^{ij}\nabla_i K\nabla_j K$.\\
\indent We study the evolution of the trace of $K$. We get
\begin{equation}\label{evtraccia}
\begin{aligned}
\partial_t\left(g^{ab}K_{ab}\right)&=2\textup{Ric}^{ab}K_{ab}+g^{ab}\left(\partial_tK_{ab}\right)
\\
&=2\textup{Ric}^{ab}K_{ab}+g^{ab}\left(\Delta K_{ab}+\mathcal T_{ab}^{ik}K_{ik}\right).
\end{aligned}
\end{equation}
Noticing that $\Delta\left(\textup{tr}(K)\right)^2=2g^{ab}\Delta K_{ab}\textup{tr}(K)+2\left|\nabla\textup{tr}(K)\right|^2$, we conclude
\begin{equation*}
\partial_t\left(\textup{tr}(K)\right)^2\leq \Delta\left(\textup{tr}(K)\right)^2-2\left|\nabla\textup{tr}(K)\right|^2+C|\textup{Rm}||K||\textup{tr}(K)|.
\end{equation*}
We finally estimate the divergence of $K$, which gives
\begin{equation*}
\partial_t\left(\nabla\cdot K\right)_b=2\textup{Ric}^{ja}\nabla_j K_{ab}+g^{ja}\nabla_j\left(\Delta K_{ab}+\mathcal T_{ab}^{ik}K_{ik}\right).
\end{equation*}
Using normal coordinates and formulas for the commutations of derivatives, we have that 
\begin{equation*}
\nabla_a\Delta K_{ab}=\Delta\left(\nabla \cdot K\right)_b+\nabla \textup{Rm}*K+\textup{Rm}*\nabla K,
\end{equation*}
and thus the conclusion follows.
\end{proof}
\begin{dfn} Let $(M,g_t,K_t)$ a solution to equation \eqref{eqricci} as above. We then set 
\begin{equation}\label{mut}
\mu_t:=\frac12\left(\textup{Scal}_t-|K_t|^2+\left(\textup{tr}_{g_t}K_t\right)^2\right),
\end{equation}
and 
\begin{equation}\label{Jt}
J_t:=\nabla\cdot K_t-d\left(\textup{tr}_{g_t}K_t\right),
\end{equation}
\end{dfn}
\begin{lem} Let $(M,g_t,K_t)$ and \eqref{mut}, \eqref{Jt} as above. Then there exists a universal constant $C>0$ such that
\begin{enumerate}[label=\textup{(\roman*)}]
\item $\partial_t|J_t|^2\leq \Delta |J_t|^2-2|\nabla J_t|^2+2|\textup{Ric}_t||J_t|^2+C|\nabla\textup{Rm}_t||K_t||J_t|+|\textup{Rm}_t||\nabla K_t||J_t|$;
\item $\partial_t\mu_t=\Delta \mu_t+2\left|\textup{Ric}_t\right|^2+2|\nabla K_t|^2-2|\nabla \textup{tr}(K_t)|^2+\textup{Rm}_t*K_t*K_t$.
\end{enumerate}
\end{lem} 
\begin{rem}\label{nosmoothness23} The 1-form $J$ could approach zero, thus $t\mapsto |J|$ is not smooth but $t\mapsto |J|^2$ is.
\end{rem}
\begin{proof}
In coordinates, we have $J_b=\left(\nabla\cdot K\right)_b-\nabla_b\left(\textup{tr}(K)\right)$. We then compute the evolution of the norm of this form. Since, in normal coordinates, 
\begin{equation*}
\begin{aligned}
\nabla_b \Delta \textup{tr}(K)&=\nabla_b\nabla_c\nabla_c\textup{tr}(K)=\nabla_c\nabla_b\nabla_c\textup{tr}(K)+\textup{Rm}*\nabla K
\\
&=\Delta\left(\nabla_b\textup{tr}(K)\right)+\nabla\textup{Rm}*K+\textup{Rm}*\nabla K
\end{aligned}
\end{equation*}
and $g^{\alpha\beta}\Delta K_{\alpha\beta}=\Delta\textup{tr}(K)$, we conclude
\begin{equation}\label{dtrK218}
\begin{aligned}
\partial_t \left(\nabla_b\textup{tr}(K)\right)=\Delta\left(\nabla_b\textup{tr}(K)\right)+\nabla\textup{Rm}*K+\textup{Rm}*\nabla K.
\end{aligned}
\end{equation}
Combining Lemma \ref{lemma21i} (iv) with \eqref{dtrK218}, we obtain
\begin{equation*}
\partial_t J_b=\Delta J_b+\nabla\textup{Rm}*K+\textup{Rm}*\nabla K.
\end{equation*}
and thus 
\begin{equation}\label{|J|2ineq223}
\partial_t|J|^2\leq \Delta |J|^2-2|\nabla J|^2+2|\textup{Ric}||J|^2+C|\nabla\textup{Rm}||K||J|+|\textup{Rm}||\nabla K||J|.
\end{equation}
Finally, using \eqref{scalcurvev}, 
\begin{equation}\label{magg1224}
\begin{aligned}
\frac{\partial \mu}{\partial t}=\Delta \mu+2\left|\textup{Ric}\right|^2+2|\nabla K|^2-2|\nabla \textup{tr}(K)|^2+\textup{Rm}*K*K.
\end{aligned}
\end{equation}
\end{proof}
\subsection{Short time existence of the heat flow}\label{shorttimeK_t} 
In the previous Section, we have remarked that $g_t$ exists for every $t\in [0,\infty)$ and $(M^n,g_t)$ is (suitably) converging to $\R^n$. We now show that also $K_t$ is converging to zero for $t\to\infty$. Remember that, by Lemma \ref{lemma21i}, the squared norm of $K_t$ satisfies 
\begin{equation*}
\partial_t|K|^2\leq \Delta |K|^2-2|\nabla K|^2+C|\textup{Rm}_t||K|^2,
\end{equation*}
for some universal constant $C>0$, and that, by \eqref{ineq422}, $|\textup{Rm}_t|\in L^1((0,\infty),dt)$.\\ 
\indent While the long time existence of $g_t$ is widely studied in literature, for example in \cite{shi}, \cite{li}, \cite{chen}, the short time existence for $K_t$ satisfying \eqref{eqricci} follows from the classical result of parabolic short time existence of \cite{gerhardt}, combined with the techniques of \cite{shi} since we are in a non-compact manifold.
\begin{dfn} From now on, $(M,g_t,K_t)$ will always be a solution to \eqref{eqricci} with $(M,g_0,K_0)$ satisfying \textup{Definition \ref{dfnasflids}}. We say that $(M,g_t,K_t)$ is a \textit{heat flow of a small initial data set}.\\
\indent If we want to underline that $(M,g_0,K_0)$ is $\varepsilon$-small, then we say that $(M,g_t,K_t)$ is a \textit{heat flow of a $\varepsilon$-small initial data set}.
\end{dfn}
We show that for short times the norm of the tensor $K_t$ remains bounded, and this boundedness can be bootstrapped to every derivative.
\begin{lem}\label{afKfinitetime} Let $(M,g_t,K_t)$ be a heat flow of a small initial data set. For every $T>0$, there exists $C_T>0$, $C_T\stackrel{T\to\infty}{\nearrow}\infty$, such that 
\begin{equation}
\|K_t\|_{W^{1,\infty}_{-\frac{n}2-\delta}}\leq C_T,
\end{equation}
for every $t\in [0,T]$.
\end{lem}
\begin{proof}
By the assumptions, we have 
\begin{equation*}
|K_0|+r|\nabla K_0|\leq Cr^{-\frac{n}2-\delta}
\end{equation*}
for $r>1$. Define $u(\cdot,t):=r^{n+2\delta}|K_t|^2$, which satisfies $u(\cdot,0)\leq C^2$. Moreover, using Lemma \ref{lemma21i} (i),
\begin{equation*}
\partial_t u=r^{n+2\delta}\partial_t |K|^2\leq r^{n+2\delta}\Delta |K|^2-2r^{n+2\delta}|\nabla K|^2+C|\textup{Rm}|\left(r^{-n-2\delta}|K|^2\right).
\end{equation*}
By direct computation we also have
\begin{equation*}
r^{n+2\delta}\Delta |K|^2=\frac{\Delta r^{-n-2\delta}}{r^{-n-2\delta}} u+\Delta u+2\frac{\nabla r^{-n-2\delta}}{r^{-n-2\delta}}\cdot \nabla u.
\end{equation*}
Note that $\Delta=\Delta_{g_t}$ can be compared to $\Delta=\Delta_{g_0}$ along the Ricci flow. The same holds for $\nabla=\nabla_{g_t}$. In conclusion, since $|\textup{Rm}_t|\leq C$ for every positive time,
\begin{equation}
\partial_t u\leq \Delta u+Cu+X\cdot\nabla u,
\end{equation}
and thus $u\leq C_T$ on $[0,T]$. Since the same argument allows to show that also $\nabla K_t$ is controlled (using Lemma \ref{lemma21i} (ii)), the thesis follows.
\end{proof}
Actually, the norm of $K_t$ and its derivatives are decreasing in $t$. The following Lemma, and its generalization to higher order derivatives Lemma \ref{nablaklemma} then prove long time existence of the heat flow.
\begin{lem}\label{lemma312} There exist a universal $C>0$ and an exponent $\delta'\in(0,\delta)$ such that 
\begin{equation}
\left|K_{t}\right|\leq C\|K_{0}\|_{L^\infty_{-\frac{n}2-\delta}}(1+t)^{-\frac{n}4-\frac{\delta'}{2}}
\end{equation}
for every $t\in [0,\infty)$.
\end{lem} 
The proof is divided into two steps. 
\begin{proof}[Step 1]
Chose $p\left(\frac{n}2+\delta\right)>n$. Consider a positive solution $v>0$ to the system
\begin{equation} \label{heatv331}
\begin{cases}
\partial_t v=\Delta v\\
v(x,0)=r^{-\frac{n}2-\delta}.
\end{cases}
\end{equation}
Remember that $r$ is, by definition, a strictly positive smooth function on $B$, while it coincides with $|\vec x|$ on $M\setminus B$. For every fixed $T>0$, it is easy to prove, using maximum principle, that there exists $C_T>0$ such that 
\begin{equation}\label{localboundedness333}
|v|\leq C_T r^{-\frac{n}2-\delta}, \qquad |\nabla v|\leq C_Tr^{-\frac{n+2}2-\delta} \qquad \forall t\in [0,T].
\end{equation}
By the largeness of $p$ we have $v_0^p\in L^1(M)$. Then, differentiating the integral,
\begin{equation*}
\begin{aligned}
\frac{d}{dt}\int_M v^p \ dV_t&=\int_M pv^{p-1}\partial_t v \ dV_t-\int_M \textup{Scal}_tv^p \ dV_t\\
&=p\int_\Sigma v^{p-1}\Delta v \ dV_t-\int_M \textup{Scal}_tv^p \ dV_t\\
&\leq \sup_M|\textup{Scal}_t|\int_M v^p \ dV_t,
\end{aligned}
\end{equation*}
using integration by parts and \eqref{localboundedness333}. Since we know that $\sup_M|\textup{Scal}_t|\in L^1((0,\infty),dt)$, by Gronwall's lemma 
\begin{equation*}
\|v(t)\|_{L^p}\leq C\|v_0\|_{L^p}.
\end{equation*}
By the Li-Yau inequality, following the approach in \cite{li}, one finds that
\begin{equation*}
v(y,2t)\geq 2^{-C}\exp\left(-\frac{d_{g(t)}(x,y)^2}{2t}(1+t)^{C\varepsilon}\right)v(x,t),
\end{equation*}
for every $t>0$, where $d_{g(t)}$ is the distance induced on $M$ by the metric $g_t$ and $C$ is again a universal constant. Thus, proceeding as in \cite{li} or, more precisely as in the proof of Proposition \ref{prp28}, we have 
\begin{equation}\label{eq218}
v(x,t)\leq C_p(1+t)^{\frac{-\frac{n}2+(2n+1)o_\varepsilon(1)}{p}}.
\end{equation}
using also Lemma \ref{chenepsilondecay}. Since $p>\frac{n}{\frac{n}2+\delta}$ is arbitrary, we note that taking the limit for $p\searrow\frac{n}{\frac{n}2+\delta}$ and choosing $\varepsilon$ suitably small with respect to $n$, $C$ and $\delta$, we find $\delta'>0$ such that 
\begin{equation*}
v(x,t)\leq C(1+t)^{-\frac{n}4-\frac{\delta'}2}.
\end{equation*}
\end{proof}
\begin{proof}[Step 2]
Using \cite[Lemma 4.6]{li}, we get 
\begin{equation*}
\left(\partial_t-\Delta\right)\frac{|K|}{v}=\frac{(\partial_t-\Delta)|K|}{v}+X\cdot\nabla\left(\frac{|K|}{v}\right).
\end{equation*}
Setting $w(x,t)=\frac{|K(x,t)|}{v(x,t)}$, then
\begin{equation*}
\left(\partial_t-\Delta\right)w\leq C|\textup{Rm}|w+X\cdot \nabla w
\end{equation*}
and $w(x,0)=r^{\frac{n}2+\delta}|K(x,0)|\leq \|K(0)\|_{L^\infty_{-\frac{n}2-\delta}}$. Thus, using the maximum principle and the fact that $\sup|\textup{Rm}|\in L^1(0,\infty)$, 
\begin{equation*}
w(x,t)\leq C\|K_0\|_{L^\infty_{-\frac{n}2-\delta}} \qquad \forall t>0,
\end{equation*}
and thus $|K_t|\leq C\|K_0\|_{L^\infty_{-\frac32-\delta}}(1+t)^{-\frac{n}4-\frac{\delta'}{2}}$.
\end{proof}
We conclude the Section with the following bootstrapping result. A proof of this result can be found in \cite[Thm. 4.7]{li}. Note that in the following the constants $C_k$, $k\geq 2$, unlike the universal constant $C$, depends on the initial metric $g_0$. In the context of the following Lemma, these constant can be sharpened in a way depending on $\varepsilon$, but we do not need it in the computation of this paper.\\
\indent In the following and for the whole rest of the paper, we will always assume that $(M,g_0,K_{g_0})$ is an initial data set $\varepsilon$-close to $\R^n$ in the sense of Definition \ref{dfnasflids}. We will not repeat this assumption in the next statements.
\begin{lem}\label{nablaklemma} 
Then, there exists $C>0$ such that, for $k=0,1$, 
\begin{equation*}
(1+t)^\frac12|\nabla^k \textup{Rm}_{g_t}|+|\nabla^k K_{t}|\leq C\varepsilon (1+t)^{-\frac{n}4-\frac{\delta'}2-\frac{k}2},
\end{equation*}
for every $t\in[0,\infty)$. Moreover, for every $k\geq2$, there exists $C_k>0$ such that 
\begin{equation*}
\begin{aligned}
\left|\nabla^k\textup{Rm}_{g_t}\right|&\leq C_k(1+t)^{-\frac{n+2}4-\frac{\delta'}2-\frac{k}2}, \qquad \left|\nabla^kK_{t}\right|&\leq C_k(1+t)^{-\frac{n}4-\frac{\delta'}2-\frac{k}2},
\end{aligned}
\end{equation*}
for every $t\in[0,\infty)$. 
\end{lem}
\subsection{Preserved quantities along the flow}\label{preservedquantities}
It was first remarked in \cite{daima} that the ADM-energy is constant along the Ricci flow, that is, setting 
\begin{equation}
E(t):=\lim_{R\to\infty} \frac{R}{8\pi}\int_{|\vec x|=R}\left(\textup{Ric}_{ij}(t)-\frac{\textup{Scal}_t}{2}g_{ij}(t)\right)\nu_i\nu_j \ dS,
\end{equation}
we have that $\displaystyle \frac{dE}{dt}=0$ for every $t$ for which the flow is defined. See also \cite{li} and \cite{lee} for further comments on this fact. On the other hand, as briefly recalled in the Introduction, also the linear momentum is defined as a limit of flux integrals over spheres. For simplicity, we set here $\vec P=\vec P_{\textup{ADM}}$, with components $P_j$. At time $t$ over the flow $(M,g_t,K_t)$, it is defined as
\begin{equation}
P_j(t):=\frac1{8\pi}\lim_{R\to\infty}\int_{|\vec x|=R}\Pi_{ij}(t)\nu_i\ dS,
\end{equation}
where $dS$ is the metric restricted to $|\vec x|=R$ and $\Pi_{ij}(t)=\left(\textup{tr}_{g_t}K_t\right)(g_t)_{ij}-(K_t)_{ij}$. We have the following analogous for the ADM-linear momentum.
\begin{prp}\label{prp39} Let $(M,g_t,K_t)$ be a heat flow of a small initial data set. Then 
\begin{equation*}
\frac{d P_j}{dt}=0
\end{equation*}
for every $t>0$ and $j\in\{1,2,3\}$. Thus $|\vec P(t)|$ is constant along the flow.
\end{prp}
\begin{proof} The proof is quite classical. Interchanging limit and derivative,
\begin{equation*}
\frac{d P_j}{dt}=\frac1{8\pi}\lim_{R\to\infty}\int_{|\vec x|=R}\partial_t \Pi_{ij}\nu_i \ dS.
\end{equation*}
Since $\Pi_{ij}:=\textup{tr}(K)g_{ij}-K_{ij}$, we have, by \eqref{evtraccia}, \eqref{eqricci} and \eqref{evK}
\begin{equation*}
\begin{aligned}
\partial_t\Pi_{ij}&=\partial_t\textup{tr}(K)g_{ij}+\textup{tr}(K)\frac{\partial g_{ij}}{\partial t}-\partial_t K_{ij}
\\
&=g^{ab}\Delta K_{ab}g_{ij}+\textup{Rm}*K-\Delta K_{ij}.
\end{aligned}
\end{equation*}
By Lemma \ref{afKfinitetime}, choosing $T>0$ there exists $C_T>0$ such that 
\begin{equation*}
|K_t|\leq C_Tr^{-\frac{n}2-\delta}, \qquad |\nabla K_t|\leq C_Tr^{-\frac{n+2}2-\delta}, \qquad |\nabla^2K_t|\leq C_Tr^{-\frac{n+4}2-\delta},
\end{equation*}
for every $r$ large and $t\in [0,T]$. Thus 
\begin{equation*}
|\partial_t \Pi_{ij}|\leq C_Tr^{-\frac{n+4}2-\delta},
\end{equation*}
since we already now that $|\textup{Rm}_t|\leq C_Tr^{-\frac{n+2}2-\delta}$. This implies that 
\begin{equation*}
\left|\int_{|\vec x|=R} \partial_t\Pi_{ij} \nu_i \ dS\right|\leq \textup{Area}\left(\mathbb S_R\right)\left(\sup_{|\vec x|=R}|\partial_t\Pi_{ij}|\right)\leq C_TR^{-\frac{n}2-\delta}\stackrel{R\to\infty}{\to} 0.
\end{equation*}
Thus, for every $T>t_0>0$, 
\begin{equation*}
\frac{d P_j}{dt}(t_0)=\frac1{8\pi}\lim_{R\to\infty}\int_{|\vec x|=R}\partial_t \Pi_{ij}\big|_{t=t_0}\nu_i \ dS=0.
\end{equation*}
Since $P_j(t)$ is continuous on $[0,T]$, for every $T>0$, then $\vec P(t)=\vec P(0)$ for every $t>0$.
\end{proof}
\section{Topological stability of the total non-positive energy}\label{sect4}
In this Section, we prove the topological stability stated in Theorem \ref{mainthm16}. In particular, we will find that the density function satisfies an heat-type inequality with a forcing term. The presence of this term prevents to apply the minimum principle along the flow to show that the non-negativity of $\rho$ is preserved, as in \cite{carforamarzuoli} in a different setting. The main difference with \cite{carforamarzuoli} is that, in their setting, if at the initial time $(M,g,K)$ satisfies the Dominant Energy Condition (DEC), then $(M,g_t,K_t)$ satisfies the DEC for every $t>0$ for which the flow exists. On the contrary, we devote this note to estimating the failure of the DEC at later times along the flow \eqref{heateq14}.
\\
\indent Section \ref{sectionEt} is devoted to carefully estimate the forcing term. Once this has been done, we deduce a control on the total energy of the density $\rho$ at every time, provided its negative part at the initial time and the initial data set are small.
\begin{dfn} Let $(M^n,g_t,K_t)$ be a heat flow of an $\varepsilon$-small initial data set. We define the \textit{total non-positive energy of the system} at time $t$ as 
\begin{equation}\label{totalenergydfn}
\int_M \rho_t^- \ dV_{g_t}\geq0,
\end{equation}
where $\rho_t:=\mu_t-|J_t|$ is the \textit{density function} of the flow.
\end{dfn}
\begin{rem}
If we assume that at the initial time $\mu_0$, $|J_0|\in L^1(M)$, then we can prove that $\textup{Scal}_t$ and $|J_t|$ are in $L^1(M)$ for every $t>0$, using the techniques of \cite[Lemma 10]{mcferonszekelyhidi}.
\end{rem}
\begin{rem} In the time-symmetric case $K_t\equiv 0$, the definition of \eqref{totalenergydfn} becomes the \textit{total non-positive curvature} of the evolving Riemannian manifold $(M^n,g_t)$.
\end{rem}
\subsection{Evolution of the dominant energy condition}
According to Remark \ref{nosmoothness23}, the function $\rho$ is not smooth. Thus, in order to do smooth computations on the evolution of this density, we alternatively consider the auxiliary function $\rho_\eta:=\mu-J_\eta$, where $J_\eta:=\sqrt{|J|^2+\eta}$. Since
\begin{equation*}
\partial_tJ_\eta=\frac{\partial_t |J|^2}{2\sqrt{|J|^2+\eta}},
\end{equation*}
and by \eqref{|J|2ineq223} and  
\begin{equation*}
\Delta J_\eta=\frac{\Delta |J|^2}{2\sqrt{|J|^2+\eta}}-\frac{|\nabla|J|^2|^2}{4\left(|J|^2+\eta\right)^\frac32},
\end{equation*}
we get
\begin{equation*}
\begin{aligned}
\partial_tJ_\eta &\leq \frac{\Delta |J|^2}{2\sqrt{|J|^2+\eta}}-\frac{|\nabla J|^2}{\sqrt{|J|^2+\eta}}+2|\textup{Ric}||J|+C|\textup{Rm}||\nabla K|+C|\nabla\textup{Rm}||K|
\\
&\leq \Delta J_\eta+\frac{\left|\nabla |J|\right|^2}{\sqrt{|J|^2+\eta}}-\frac{|\nabla J|^2}{\sqrt{|J|^2+\eta}}+C|\textup{Rm}||\nabla K|+C|\nabla\textup{Rm}||K|,
\end{aligned}
\end{equation*}
where we used that $|J|\leq C|\nabla K|$ and $\nabla |J|^2= 2\left(\nabla J\right)J$ which, combined with the fact that $|J|\leq J_\eta$, implies that  
\begin{equation*}
\frac{|\nabla|J|^2|^2}{4\left(|J|^2+\eta\right)^\frac32}\leq \frac{\left|\nabla J\right|^2}{\sqrt{|J|^2+\eta}}.
\end{equation*}
Thus we obtain
\begin{equation}\label{magg2229}
\left(\partial_t-\Delta\right)J_\eta\leq C|\textup{Rm}||\nabla K|+C|\nabla\textup{Rm}||K|.
\end{equation}
It follows from \eqref{magg1224} and \eqref{magg2229} that  there exists $\mathcal E_t=\mathcal E_t(x)$ such that 
\begin{equation*}
\left(\partial_t-\Delta\right)\rho_\eta=\left(\partial_t\mu-\Delta \mu\right)-\left(\partial_t J_\eta-\Delta J_\eta\right)\geq -\left|\mathcal E_t\right|,
\end{equation*}
where
\begin{equation}\label{mathcalE}
|\mathcal E_t|\leq C\left(|\textup{Ric}_t|^2+|\nabla K_t|^2+|\textup{Rm}_t||K_t|^2+|\textup{Rm}_t||\nabla K_t|+|K_t||\nabla\textup{Rm}_t|\right).
\end{equation}
\begin{rem}
We remark that the upper bound function $\mathcal E_t$ is independent of the regularization parameter $\eta$. In a certain sense, the error function $\mathcal E_t$ measures (in absolute value) the possible failing of the DEC condition due to the possible decrease of $\rho_\eta$ for large times.
\end{rem}
\subsection{Estimates on the error $\mathcal E_t$}\label{sectionEt}
We show that $|\mathcal E_t|$ decays suitably in space and time, provided $(M,g_0,K_0)$ is suitably close to $(\R^n,g_\textup{Eucl},0)$. Before this proof, we remark that $\left|\nabla^k\textup{Rm}_{g_t}\right|$ is controlled for every $k\geq 2$ with a constant independent of $\varepsilon$ by \cite[Lemma 5.2]{li}.
\begin{lem}\label{lem32} Let $(M,g_t,K_t)$ be a heat flow of an $\varepsilon$-small initial data set. Then, for $k=0,1$ there exists a universal $C>0$, $\beta_k,\beta_k'>0$ and $\delta''>0$, such that 
\begin{equation}\label{eq39}
\begin{aligned}
&\left|\nabla^k\textup{Rm}_{g_t}(x)\right|\leq C\varepsilon t^{-1-\beta_k}r^{-k-\frac{n-2}2-\beta_k'},
\\
&|K_{t}(x)|\leq C\varepsilon r^{-\frac{n}2-\delta''}, \qquad |\nabla K_{t}(x)|\leq C\varepsilon t^{-1-\beta_1}r^{-\frac{n-2}2-\beta_1'},
\end{aligned}
\end{equation}
where $r=r(x)$, for every $x\in M$ and $t>0$.
\end{lem}
\begin{rem}
Proceeding as in the following proof, also \eqref{eq17} follows from the statement of Lemma \ref{lem32}, dividing the cases $r\gtrsim t^\frac12$ and $t^\frac12\gtrsim r$. The convergence to zero of \eqref{eq17} is of the form $t^{-\gamma}$, with $\gamma>0$ very small.
\end{rem}
\begin{proof}We review the method used by \cite{li} in order to deduce the decay of $\textup{Rm}_t$ and its derivatives. We reproof also the first inequality in \eqref{eq39} in order to let the small parameter $\varepsilon$ to appear on the right hand side.\\
\indent Let $\eta>0$ be a parameter to be fixed, and consider the decomposition 
\begin{equation*}
M=D\cup \left(M\setminus D\right),
\end{equation*}
where 
\begin{equation*}
D:=\left\{(x,t)\in M\setminus \Omega\times [0,\infty): \ r(x)\geq t^{\frac12+\eta}\right\}.
\end{equation*}
Thus we have two cases.
\begin{enumerate}[label=\textup{(\roman*)}]
\item If $(x,t)\notin D$, then using Lemma \ref{nablaklemma} we get 
\begin{equation*}
|\textup{Rm}_t|\leq C\varepsilon (1+t)^{-\frac{n+2}4-\frac{\delta'}2}\leq C\varepsilon t^{-1-\beta} r^{-\frac{n-2}2-\beta'},
\end{equation*}
for some $\beta=\beta(\eta)>0$, $\beta'=\beta'(\eta)>0$.
\item On the other hand, if $(x,t)\in D$, we proceed using maximum principle. Let at first $(x,t)$ be an interior point. Then, setting $w(x,t):=r^{n+2+2\delta_1}|\textup{Rm}_t|^2$, we find
\begin{equation*}
\left(\partial_t-\Delta\right)w\leq Bw+X\cdot\nabla w+C|\textup{Rm}|w,
\end{equation*}
where 
\begin{equation*}
B:=\frac{2|\nabla h|^2-h\Delta h}{h^2}, \qquad h=r^{n+2+2\delta_1}.
\end{equation*}
By the definition of $D$, we find
\begin{equation*}
|B|\leq Cr^{-2}\leq Ct^{-1-2\eta},
\end{equation*}
and thus $|B(\cdot,t)|$ is integrable in time. Using also the integrability of $|\textup{Rm}_t|\in L^1(0,\infty)$, we find 
\begin{equation*}
w(x,t)\leq Cw(x,0)\leq C\|\textup{Rm}(0)\|_{L^\infty_{-\frac{n+2}2-\delta}}^2\leq C\varepsilon^2
\end{equation*}
for some universal constant $C>0$ and for every $t>0$, choosing $\delta_1\leq\delta$. We obtain that
\begin{equation}\label{eq37}
|\textup{Rm}_t|\leq C\varepsilon r^{-\frac{n+2}2-\delta_1},
\end{equation}
uniformly in $t$. On the other hand, the same conclusion also holds on the boundary $\partial D$. In fact, if the point $(x,t)$ satisfies $r=t^{\frac12+\eta}$, using again Lemma \ref{nablaklemma}, we have
\begin{equation}\label{eq38}
|\textup{Rm}_t|\leq C\varepsilon t^{-\frac{n+2}4-\frac{\delta'}2}=C\varepsilon r^{-\frac{n+2}2-\delta''},
\end{equation}
for some $\delta''>0$ depending on $\delta'$. Thus \eqref{eq37} holds on the whole set $D$. Possibly choosing $\eta$ suitably small, combining \eqref{eq37} with $r^{-2}\leq t^{-1-2\eta}$ we conclude that 
\begin{equation*}
|\textup{Rm}_t|\leq C\varepsilon t^{-1-\beta}r^{-\frac{n-2}2-\beta'}.
\end{equation*}
\end{enumerate}
Choosing the smallest $\beta$ and $\beta'$ between point (i) and point (ii) we have \eqref{eq39} for $k=0$. The same approach, applied to \eqref{evdercovcur}, using the other estimate in Lemma \ref{nablaklemma}, gives the result for $k=1$. On the other hand, in the case of the tensor $K_t$ we proceed in a similar way. 
\begin{enumerate}[label=\textup{(\roman*)}]
\item If $(x,t)\notin D$, Lemma \ref{lemma312} implies 
\begin{equation}\label{primocasosolospazio}
|K_t|\leq C\varepsilon (1+t)^{-\frac{n}4-\frac{\delta'}2}\leq C\varepsilon r^{-\frac{n}2-\beta},
\end{equation}
for some $\beta>0$.
\item On the other hand, if $(x,t)\in D$, using the maximum principle as above with $w(x,t):=r^{n+2\delta_1}|K_t|^2$ and $\delta_1\leq \delta$, we find 
\begin{equation}\label{secondocasosolospazio}
|K_t|\leq C\varepsilon r^{-\frac{n}2-\delta_1},
\end{equation}
uniformly in $t$. Since, as above, this estimate also holds on the boundary, then the thesis follows. Applying the same procedure to point (ii) of Lemma \ref{lemma21i}, also using \eqref{eq39} proved above, we conclude the proof.
\end{enumerate}
\end{proof}
\begin{rem}\label{uniformestimateRm} Combining for example \eqref{eq37} and \eqref{eq38}, the proof above also shows that $|\textup{Rm}_t|\leq C\varepsilon r^{-\frac{n+2}2-\delta''}$ for some $\delta''>0$, uniformly in $t$. Similarly, the combination of the analogous of \eqref{primocasosolospazio} and \eqref{secondocasosolospazio} for $k=1$ gives
\begin{equation}\label{improvedestimatenablaK}
|\nabla K_{g_t}|\leq C\varepsilon r^{-\frac{n+2}2-\delta''}.
\end{equation}
\end{rem}
We combine the estimates obtained in Lemma \ref{lem32} in order to have the upper bound for $\mathcal E_t$.
\begin{lem} Let $(M,g_t,K_t)$ be a heat flow of an $\varepsilon$-small initial data set. Then there exist two scalar functions, $\alpha:[0,\infty)\to(0,\infty)$ and $f:[0,\infty)\to [0,\infty)$ such that 
\begin{equation*}
\alpha\in L^1(0,\infty), \qquad f(r(\cdot))\in L^1(M),
\end{equation*}
and a universal constant $C>0$ such that 
\begin{equation*}
|\mathcal E_t|\leq C\varepsilon \alpha(t)f(r).
\end{equation*}
\end{lem}
\begin{proof}
We estimate each term in \eqref{mathcalE}.
\begin{enumerate}[label=(\roman*)]
\item Combining Remark \ref{uniformestimateRm} and Lemma \ref{lem32}, we get 
\begin{equation*}
|\textup{Ric}|^2=|\textup{Ric}| |\textup{Ric}| \leq C\varepsilon^2 t^{-1-\beta} r^{-n-\beta'}.
\end{equation*}
\item Combing \eqref{improvedestimatenablaK} and Lemma \ref{lem32}.
\item Using  \eqref{eq39} we get 
\begin{equation*}
|\textup{Rm}||K|^2\leq C\left(\varepsilon t^{-1-\beta}r^{-\frac{n-2}2-\beta'}\right)\left(\varepsilon r^{-n-2\delta'}\right).
\end{equation*}
\item Proceeding as above, combining Remark \ref{uniformestimateRm} and Lemma \ref{lem32}, we get
\begin{equation*}
|\textup{Rm}||\nabla K|\leq C\left(\varepsilon t^{-1-\beta} r^{-\frac{n-2}2-\beta'}\right)\left(\varepsilon r^{-\frac{n+2}2-\beta'}\right).
\end{equation*}
\item We conclude using Lemma \ref{lem32}, obtaining
\begin{equation*}
|K||\nabla\textup{Rm}|\leq C\left(\varepsilon r^{-\frac{n}2-\delta'}\right)\left(\varepsilon t^{-1-\beta}r^{-\frac{n}2-\beta'}\right).
\end{equation*}
\end{enumerate}
\end{proof}
\subsection{An example of small initial data sets}
\label{familyexample} We propose here an example of a family of small initial data sets. In particular, this family satisfies the hypotheses of Corollary \ref{mainthm1}, but the energy condition is only true outside a compact set. Moreover, as we will see in the proof of Proposition \ref{prop65}, to prove Corollary \ref{mainthm1} it is sufficient to replace \eqref{initial115} by 
\begin{equation}\label{totaldensityvarphi}
\int_M \rho_0^- \varphi \ dV_g\geq -\sigma,
\end{equation}
where $\varphi$ is a cut-off function such that $\varphi\equiv 1$ at infinity and the support of $|\nabla\varphi|$ is compact. This allows us to avoid assuming anything about $\rho_0$ on a compact set. In this case, the constant $C$ in the conclusion of Corollary \ref{mainthm1} also depends on the support of the gradient of the cut-off function $|\nabla \varphi|$.\\
\indent Consider an asymptotically Euclidean initial data set $(M,g,K)$ of order $\delta<\frac{n-2}{2}$ such that $\mu\geq|J|$. The energy of this system, say $E$, could be arbitrarily large.  Fix a cut-off function $\eta:[0,\infty)\to [0,1]$ such that $\eta\equiv 0$ if $r\geq 2$ and $\eta\equiv 1$ if $r\leq 1$. The, for every $R>0$, we can define
\begin{equation}\label{gluing}
\hat g:=\eta\left(\frac{r}{R}\right)g_\textup{Eucl}+(1-\eta)\left(\frac{r}{R}\right)g.
\end{equation}
Note that, once $R$ is fixed, $\hat g-g_\textup{Eucl}\equiv 0$ for $r\leq R$ and it coincides with $g-g_\textup{Eucl}$ for $r\geq 2R$. Moreover, if we choose $R>0$ so that $r^{\frac12+\delta}|g-g_\textup{Eucl}|<\varepsilon$ for every $r\geq R$, we find that, for $r\in (R,2R)$, 
\begin{equation*}
\left|\hat g_m-g_\textup{Eucl}\right|=\left|(1-\eta)\left(\frac{r}{R}\right)\left(g-g_\textup{Eucl}\right)\right|\leq \varepsilon r^{-\frac12-\delta}.
\end{equation*}
Possibly enlarging $R>0$, the same hold for $r^{\frac32+\delta}\left|\partial \left(\hat g-g_\textup{Eucl}\right)\right|$. The same can be done to the second fundamental form $K$, obtaining $\hat K$. Thus $(M,\hat g,\hat K)$ is $\varepsilon$-close to the Euclidean space, and it has the properties listed in Lemma \ref{Lemma19aux}. 
Note that however the gluing procedure above does not preserve the fact that $\mu-|J|\geq0$. However, $\hat\mu-|\hat J|_{\hat g}$ is identically equal to $\mu-|J|$ outside a compact set. This is sufficient to employ Corollary \ref{mainthm1} with the additional hypothesis \eqref{totaldensityvarphi}, as we see in the proof of Proposition \ref{prop65} below.
\subsection{Total energy along time}
We follow the approach used in \cite{mcferonszekelyhidi}.
\begin{prp}\label{prop65} 
Fix $n\geq 3$, $\delta\in \left(0,\frac{n-2}2\right)$ and $\sigma\geq 0$. Let $M^n$ be as above. Let $\varphi\in C^\infty(M;\R)$ be a smooth non-negative function with gradient $\nabla \varphi$ boundedly supported on a fixed annulus and $\varphi\equiv 1$ outside the complement of a large ball and $\varphi\equiv0$ on a smaller ball. There exist an $\varepsilon_0(n,\delta)>0$ and constant $C>0$ only depending on the size of the support of $\nabla\varphi$ such that the following holds.\\
\indent Let $(M^n,g_0,K_0)$ be an initial data set satisfying \eqref{smallfirstdfn} with $\varepsilon<\varepsilon_0$, $k_0\geq 3$, $h_0\geq 1$. Suppose that 
\begin{equation}
\int_M \rho_0^-\varphi \ dV_{g_0}\leq\sigma.
\end{equation}
Then there exists a solution $(M^n,g_t,K_t)$ to the system \eqref{heateq14}, defined for every $t\in [0,\infty)$, converging to $(\R^n,g_\textup{Eucl},0)$ as $t\to\infty$ and a universal constant $C>0$ such that 
\begin{equation*}
\int_M \rho_t^-\varphi \ dV_t\leq\sigma+C\varepsilon,
\end{equation*}
for every $t\in [0,\infty)$.
\end{prp}
\begin{proof}  For every $\eta>0$ and $\gamma>0$, we define $u_{\eta,\gamma}(t):=\sqrt{\rho_{\eta}^2(t)+\gamma}$. It is straightforward to check that  
\begin{equation*}
\partial_t u_{\eta,\gamma}=u_{\eta,\gamma}^{-1}\rho_\eta\left(\Delta \rho_{\eta}+\mathcal E\right), \qquad \Delta u_{\eta,\gamma}\geq u_{\eta,\gamma}^{-1}\rho_\eta\Delta \rho_\eta.
\end{equation*}
Since $\rho_{\eta,\gamma}=u_{\eta,\gamma}-\rho_\eta$, we then obtain, noticing that $0\leq u_{\eta,\gamma}^{-1}\rho_\eta\leq 1$,
\begin{equation*}
\partial_t \rho_{\eta,\gamma}\leq \Delta \rho_{\eta,\gamma}+2|\mathcal E_t|.
\end{equation*}
Let $R>0$ suitably large to be fixed later. We compute the evolution 
\begin{equation*}
\begin{aligned}
\frac{\textup d}{\textup dt}\int_{B_R} \rho_{\eta,\gamma} \varphi\ dV_t&=\int_{B_R} \partial_t \rho_{\eta,\gamma}\varphi \ dV_t+\int_{B_R}\rho_{\eta,\gamma}\varphi \ \partial_t\left(dV_t\right)\\
&\leq\int_{B_R} \left(\Delta \rho_{\eta,\gamma}\right) \varphi \ dV_t+2\int_{B_R} |\mathcal E|\varphi \ dV_t-\int_{B_R} \rho_{\eta,\gamma} \textup{Scal}_t\varphi \ dV_t\\
&\leq\left|\int_{B_R} \left(\Delta \rho_{\eta,\gamma}\right)\varphi \ dV_t\right|+2\int_{B_R\setminus \textup{supp}(\varphi)}|\mathcal E| \ dV_t\\
&\quad +\frac{C}{(1+t)^{1+\delta'}}\int_{B_R}\rho_{\eta,\gamma}\varphi \ dV_t
\end{aligned}
\end{equation*}
since $\varphi\leq1$, $\rho_{\eta,\gamma}\varphi\geq 0$ and $\textup{Scal}_t\geq -\frac{C}{(1+t)^{1+\delta'}}$ for some $\delta'>0$ because of \eqref{decayRmt}. By the divergence theorem, on a fixed time interval $[0,T]$ ,
\begin{equation}\label{eq419}
\int_{B_R}\left(\Delta\rho_{\eta,\gamma}\right)\varphi \ dV_t=\int_{\partial B_R} \left(\varphi\nabla \rho_{\eta,\gamma}\right)\cdot \nu \ dS_t-\int_{B_R}\nabla_t\rho_{\eta,\gamma}\cdot \nabla_t\varphi \ dV_t.
\end{equation}
Since $|\nabla_t\varphi|\leq C$ and has compact support, and $|\nabla \rho_{\eta,\gamma}|\leq C\left(|\nabla \textup{Scal}|+|\nabla K|\right)$, using Lemma \ref{nablaklemma} we get 
\begin{equation*}
\left|\int_{B_R}\nabla_t \rho_{\eta,\gamma}\cdot\nabla_t\varphi \ dV_t\right|\leq C\varepsilon (1+t)^{-\frac{n+2}4-\frac{\delta'}2}\textup{Vol}\left(\textup{supp}\left(|\nabla\varphi|\right)\right),
\end{equation*}
for $R>0$ suitably large with respect to the size of the support of $|\nabla\varphi|$. Moreover, the integral over $\partial B_R$ in \eqref{eq419} goes to zero as $R\to\infty$, as one can see applying Lemma \ref{afKfinitetime} to the interval $[0,T]$. Combining these facts, we find that for every $\alpha,t_0,T>0$ there exists $R(\alpha,t_0,T,C)>1$ such that for every $R>R(\alpha,t_0,T,C)$ and $t\in [t_0,T]$,
\begin{equation*}
\begin{aligned}
\frac{\textup d}{\textup dt}\int_{B_R} \rho_{\eta,\gamma}\varphi  \ dV_t\leq & \ \alpha+\frac{C}{(1+t)^{1+\delta'}}\int_{B_R}\rho_{\eta,\gamma}\varphi \ dV_t\\
&+\int_{B_R\setminus \textup{supp}(\varphi)}|\mathcal E| \ dV_t+C\varepsilon (1+t)^{-1-\beta},
\end{aligned}
\end{equation*}
for $\beta>0$. Then, by the Gronwall Lemma, 
\begin{equation*}
\begin{aligned}
\int_{B_R} \rho_{\eta,\gamma}\varphi \ dV_T\leq \ & e^{I(T,t_0)}\int_{B_R}\rho_\eta\varphi \ dV_{t_0}+\alpha \int_{t_0}^T e^{I(T,t)} \ dt\\
&+\int_{t_0}^T e^{I(T,t)} \int_{B_R\setminus \textup{supp}(\varphi)}|\mathcal E| \ dV_t\\
&+C\varepsilon\int_{t_0}^T e^{I(T,t)}(1+t)^{-1-\beta} \ dt.
\end{aligned}
\end{equation*}
where, for $t\leq T$
\begin{equation*}
I(T,t):=\frac{C}{(1+T)^{\delta'}}-\frac{C}{(1+t)^{\delta'}}\leq0.
\end{equation*}
Letting $R\to \infty$, we find
\begin{equation*}
\begin{aligned}
\int_M \rho_{\eta,\gamma}\varphi \ dV_T\leq \ & \int_{M}\rho_{\eta,\gamma}\varphi \ dV_{t_0}+\alpha\left(T-t_0\right)\\
&+C\varepsilon\int_{t_0}^T h(t)\int_{M\setminus \textup{supp}(\varphi)}f(r) \ dV_t\\
&+C\varepsilon\int_{t_0}^T e^{I(T,t)}(1+t)^{-1-\beta} \ dt.
\end{aligned}
\end{equation*}
Since $\alpha$ and $t_0$ are arbitrary, and $h$ and $f(r)$ are integrable, we get 
\begin{equation*}
\int_M\rho_{\eta,\gamma}\varphi \ dV_T\leq \int_M\rho_{\eta,\gamma}\varphi \ dV_0+C\varepsilon.
\end{equation*}
We conclude as follows. Setting $\hat\rho_\gamma:=\sqrt{\rho^2+\gamma}-\rho\geq0$ and letting $\eta\to0$, by the dominant convergence theorem we get 
\begin{equation*}
\int_M \hat \rho_\gamma\varphi \ dV_T\leq \int_M\hat\rho_\gamma\varphi  \ dV_0+C\varepsilon.
\end{equation*}
Finally, since $\hat \rho_\gamma\to 2\max\{0,-\rho\}$ as $\gamma\to 0$, we conclude that 
\begin{equation*}
-\int_M \rho_T^-\varphi \ dV_T\equiv\int_{M\cap\{\rho(T)<0\}} \rho(T)\varphi \ dV_T\geq-\sigma-C\varepsilon.
\end{equation*}
\end{proof}
\section{A lower bound on the mass in terms of the total non-positive density}\label{sect5}
We conclude remarking that Corollary \ref{mainthm1} is consequence of the combination of Theorem \ref{mainthm15} with Proposition \ref{prop65} and the following folklore's Lemma.
\begin{lem}\label{folklore27} Suppose that there exists a sequence of constrained initial data sets $(g_i,K_i,J_i,\mu_i)$ on $M$ such that the following conditions hold.
\begin{enumerate}[label=\textup{(\roman*)}]
\item $g_i\to g_\textup{Eucl}$ as $i\to\infty$, in $W^{2,p}$, for some $p>3$, and in $C_{\textup{loc}}^1$;
\item $K_i\to 0$ in $C_{\textup{loc}}^1$ and $|K_i|^2\to 0$ in $L^1$;
\item For every $i\in\N$, 
\begin{equation*}
\mu_i=\frac12\left(S_{g_i}-|K_i|^2+\left(\textup{tr} K_i\right)^2\right), \qquad \nabla \cdot \Pi_{g_i,K_i}=-J_{i};
\end{equation*}
\item There exists $\{\gamma_i\}_{i\in\N}\subset \R$ such that $\gamma_i\stackrel{i\to\infty}{\longrightarrow 0}$ and, setting $\rho_i:=\mu_i-|J_i|$, 
\begin{equation*}
\int_{M} \rho_i \ dV_{g_i}\geq \gamma_i, \qquad \forall i.
\end{equation*}
\end{enumerate}
Then, 
\begin{equation*}
\liminf_{i\to\infty} \left(E(g_i)-|P(g_i)|\right)\geq 0.
\end{equation*}
\end{lem}
We refer to \cite[Lemma 3.35]{lee} for understanding assumption (i).
\begin{proof}[Proof of Corollary \ref{mainthm1}] Since $E(t)$ and $P(t)$ are constant along the flow, we have that for every $t>0$
\begin{equation*}
E(t)-|P(t)|=\frac1{8\pi}\lim_{R\to\infty}\left(\frac12\int_{|\vec x|=R} \varphi\vec\chi(t)\cdot \nu \ dS_{g(t)}-\left|\int_{|\vec x|=R} \varphi\left(\Pi(\nu,\cdot)\right)^\# \ dS_{g(t)}\right|\right),
\end{equation*}
where $\textup{div}\left(\chi(t)\right)=\textup{Scal}_{g(t)}+\mathcal R(g(t),\partial g(t),\partial^2 g(t))$, for some polynomial $\mathcal R$ which is identically zero when computed on the Euclidean metric (see \cite{li}) and $\varphi$ is a smooth non-negative function on $M$ such that $\varphi\equiv 1$ on $M\setminus B_{r_1}(\vec 0)$ and $\varphi\equiv 0$ on $B_{r_0}(\vec 0)$ with $r_1>r_0$. Using the divergence theorem we get 
\begin{equation*}
E(t)-|P(t)|=\frac1{8\pi}\lim_{R\to\infty}\left(\frac12\int_{|\vec x|<R} \nabla \cdot \left(\varphi \chi(t) \right)\ dV_{g(t)}-\left|\int_{|\vec x|<R} \nabla\cdot \left(\varphi\Pi\right) \ dV_{g(t)}\right| \right).
\end{equation*}
By the Leibniz rule,
\begin{equation*}
\nabla\cdot\left(\varphi \chi\right)=\nabla\varphi\cdot \chi+\varphi \nabla\cdot \chi, \qquad \nabla\cdot \left(\varphi\Pi\right)=\nabla\varphi\Pi-\varphi J,
\end{equation*}
and thus 
\begin{equation*}
\begin{aligned}
E(t)-|P(t)|&=\frac1{8\pi}\lim_{R\to\infty}\left(\frac12\int_{|\vec x|<R}\nabla\varphi\cdot\chi+\varphi\nabla\cdot\vec \chi \ dV_{g(t)}\right)\\
&-\frac1{8\pi}\lim_{r\to\infty}\left|\int_{\vec x|<R}\nabla\varphi\Pi+\varphi\nabla\cdot\Pi \ dV_{g(t)}\right|.
\end{aligned}
\end{equation*}
Using the triangular inequality, this gives 
\begin{equation*}
\begin{aligned}
E(t)-|P(t)|\geq \ &\frac1{16\pi}\lim_{R\to\infty}\int_{|\vec x|<R}\varphi\nabla\cdot\chi \ dV_{g(t)}-\frac1{8\pi}\lim_{r\to\infty}\int_{|\vec x|<R}\varphi|J| \ dV_{g(t)}
\\
&+\frac1{16\pi}\lim_{R\to\infty}\int_{|\vec x|<R}\nabla\varphi \chi(t) \ dV\\
&-\frac1{8\pi}\lim_{R\to\infty}\left|\int_{|\vec x|<R}\nabla\varphi \Pi(t) \ dV\right|.
\end{aligned}
\end{equation*}
Note now that $\chi(t)\to 0$ and $\Pi(t)\to 0$ as $t\to\infty$, $\varphi$ has compact support and 
\begin{equation}
\begin{aligned}
\frac{\nabla\cdot\chi}2-|J|&=\frac12\textup{Scal}_{g(t)}+\frac12\mathcal R(g(t),\partial g(t),\partial^2 g(t))-|J_t|\\
&=\rho_t+\frac12\mathcal R(g(t),\partial g(t),\partial^2 g(t))+\frac12|K_t|^2-\frac12\left(\textup{tr}_{g_t} K_t\right)^2.
\end{aligned}
\end{equation}
Using Proposition \ref{prop65} and since, combining \eqref{lemma312} and \eqref{lem32}
\begin{equation*}
\lim_{t\to\infty}\int_M |K_t|^2 \ dV_{g_t}=0,
\end{equation*}
because of the dominant convergence theorem, we end up with
\begin{equation*}
\liminf_{t\to\infty} E(t)-|P(t)|\geq \liminf_{t\to\infty}\frac1{8\pi}\int_{M}\varphi\left(\frac{\nabla\cdot\chi}2-|J|\right) \ dV_{g(t)}\geq-\sigma-C\varepsilon.
\end{equation*}
Since $E(t)$ and $P(t)$ are constant along the flow, the proof is completed.
\end{proof}

\noindent \textbf{Conflict of interest.} The author has no relevant financial or non-financial interests to disclose.
\\
\\
\textbf{Data availability.} Not applicable because no datasets were used during the current study.\\
\\
\textbf{AI disclosure.} Claude Sonnet 5.5 was used to produce Figure \ref{fig:cono} and  to suggest a readable notation for the formula \ref{distancecone}. All the results presented in this paper have been produced by the author between the end of 2024 and the end of 2025.

\bibliography{references}
	 	 \bibliographystyle{alpha}

\end{document}